\documentclass[11pt,a4paper,reqno]{amsart}
\usepackage[T1]{fontenc}
\usepackage{lmodern,amssymb,mathtools,microtype}
\usepackage[a4paper,textwidth=152mm,textheight=230mm,centering,headsep=7mm]{geometry}
\usepackage[hidelinks,pdfusetitle]{hyperref}
\newtheorem{theorem}{Theorem}[section]
\newtheorem{proposition}[theorem]{Proposition}
\newtheorem{lemma}[theorem]{Lemma}
\newtheorem{corollary}[theorem]{Corollary}
\theoremstyle{definition}

\newtheorem{example}[theorem]{Example}
\theoremstyle{remark}
\newtheorem{remark}[theorem]{Remark}
\numberwithin{equation}{section}
\newcommand{\C}{\mathbb C}
\newcommand{\R}{\mathbb R}
\newcommand{\ii}{\mathrm i}
\newcommand{\dd}{\mathrm d}
\newcommand{\Id}{\mathrm{Id}}
\newcommand{\op}{\mathrm{op}}
\newcommand{\End}{\operatorname{End}}
\newcommand{\ran}{\operatorname{ran}}
\newcommand{\rapid}{O(k^{-\infty})}
\newcommand{\Sch}{\mathcal S}
\newcommand{\trans}{\mathsf T}
\newcommand{\ang}[2]{\langle #1,#2\rangle}
\newcommand{\norm}[1]{\lVert #1\rVert}
\newcommand{\arxiv}[1]{\href{https://arxiv.org/abs/#1}{\mbox{arXiv:#1}}}
\newcommand{\doi}[2]{\href{https://doi.org/#1}{#2}}
\allowdisplaybreaks[2]
\title[Modified coherent states and the Hitchin connection]{Modified coherent states and the Hitchin connection}
\author{Jørgen Ellegaard Andersen}
\date{}
\address{Centre for Quantum Mathematics, Danish Institute of Advanced Study,\newline
  \hspace*{\parindent}University of Southern Denmark, Denmark}
\thanks{This work is supported by the "ReNewQuantum" ERC Synergy grant agreement No. 810573 and the Simons Foundation collaboration grant on New Structures in Low-Dimensional Topology.}
\begin{document}

\begin{abstract}
We determine the asymptotic expansion of a coherent state transported
by the Hitchin connection for a rigid holomorphic family of K\"ahler
structures, with and without the metaplectic correction. A matrix
Riccati equation determines the leading Gaussian, and a recursion
gives all higher coefficients. We compute the limiting angle with
the coherent line at the same point in the final fiber and give an
overlap formula for two arbitrary Gaussian leading terms. A local
curvature criterion determines when an initial line extends to a line
subbundle preserved to all orders. On the moduli space of flat
\(\mathrm{SU}(2)\)-connections with holonomy \(-\Id\) around a marked
point we compute the effect of the level shift on the coherent line,
including at critical points of the Ricci potential. At a fixed point
of a Dehn twist the geometric image and the parallel translate of each
fixed initial Gaussian have a limiting angle strictly between \(0\)
and \(\pi/2\).
\end{abstract}
\maketitle

\section{Introduction}\label{sec:intro}

In \cite{H} Hitchin constructed a projectively flat connection in the
bundle over Teichm\"uller space obtained by applying geometric
quantization to the moduli space of flat connections on a surface.
In \cite{A06} we studied the parallel transport induced by this
connection in the endomorphism bundle. In the present paper we shall
study the parallel transport in the bundle itself. We shall do this
in the general setting of \cite{A12} and of our joint work with
Gammelgaard and Lauridsen \cite{AGL}.

\subsection{The Hitchin connection}\label{sec:hintro}
Let \((M,\omega)\) be a compact connected symplectic manifold of
dimension \(2n\) and let \((L,\nabla)\) be a Hermitian line bundle
over \(M\) with a compatible connection of curvature \(-\ii\Omega\),
where \(\Omega=2\pi\omega\). Suppose we have a holomorphic family
\(J\) of K\"ahler structures on \((M,\omega)\) parametrized by a
complex manifold \(\mathcal T\). Thus the almost complex structure
on \(\mathcal T\times M\) given by the complex structure on
\(\mathcal T\) and the family \(J\) is integrable. We denote by
\(M_\sigma\) the K\"ahler manifold \((M,\omega,J_\sigma)\).

For a real vector field \(V\) on \(\mathcal T\) we define the symmetric
bivector field \(G(V)\) of type \((2,0)\) by
\[
 V'[J]=G(V)\Omega,
\]
where \(V'\) is the \((1,0)\)-part of \(V\) and the contraction on
the right-hand side is \(G^{ac}\Omega_{cb}\). We assume throughout
that the family is rigid, i.e. that \(G(V)_\sigma\) is holomorphic on
\(M_\sigma\) for all \(V\) and all \(\sigma\in\mathcal T\).

For either of the two choices of \(E\) below we let
\[
 H^{(k)}_\sigma=H^0(M_\sigma,L^k\otimes E_\sigma).
\]
We write \(H^{(k)}\) for the corresponding bundle of holomorphic
sections. All large-\(k\) assertions are understood locally on
\(\mathcal T\), uniformly on compact parameter sets. Indeed
\(L^k\otimes E_\sigma\otimes K_{M_\sigma}^{-1}\) is positive for
\(k\) sufficiently large on any such set, by curvature domination.
Kodaira vanishing and the index theorem then give locally constant
rank, and the smooth family of Dolbeault Laplacians gives a smooth
bundle of kernels. See also \cite[Theorem~4.2]{AG} and
\cite[Theorem~1.2 and Remark~5.2]{AGL}.
We write \(\Delta^E_G s=\nabla_a(G^{ab}\nabla_b s)\), using the
tensor product connection on \(L^k\otimes E_\sigma\) and the Levi-Civita
connection on \(M_\sigma\).

\smallskip
\noindent\emph{Quantization without the metaplectic correction.}
In this case \(E\) is trivial. Assume that \(H^1(M,\R)=0\) and
that \(c_1(M)=\lambda c_1(L)\) in real cohomology for some integer
\(\lambda\). Let \(F_\sigma\) be the Ricci potential of \(M_\sigma\)
normalized to have integral zero. Thus
\[
 \operatorname{Ric}_\sigma=\lambda\Omega+
          2\ii\partial_\sigma\bar\partial_\sigma F_\sigma .
\]
The real cohomology hypothesis suffices for the existence of \(F_\sigma\)
by the \(\partial\bar\partial\)-lemma. Put \(Y_V=G(V)\dd_M F\).
We use the Hitchin connection of \cite{A12} in the conventions of
\cite[Theorem~5]{AB} and \cite[Theorem~4.2]{AG}, with the symplectic
form in the latter formula equal to our \(\Omega\). Thus
\begin{equation}\label{eq:ordinaryH}
 \nabla^H_V=\partial_V+
  \frac{1}{4k+2\lambda}\left( \Delta_{G(V)}+2\nabla_{Y_V}+4kV'[F] \right).
\end{equation}

\noindent\emph{Quantization with the metaplectic correction.}
We now fix a metaplectic structure on \(M\) and let
\(E_\sigma=\delta_\sigma\), where \(\delta_\sigma^2=K_{M_\sigma}\).
In this case we assume that \(H^{0,1}(M_\sigma)=0\) for all
\(\sigma\). We need no assumption on the proportionality of the
Chern classes. By \cite[Theorem~1.2]{AGL} the Hitchin connection is
given by
\begin{equation}\label{eq:halfH}
 \nabla^{H,\delta}_V=\nabla^r_V+
       \frac{1}{4k}\left( \Delta_{G(V)}^\delta+\beta(V)\right).
 \end{equation}
Let us recall the definition of the reference connection \(\nabla^r\).
On \(L^k\) we use the pullback connection. On \(T^{1,0}M_\sigma\)
we use the Levi-Civita connection in the \(M\)-directions and the
connection \(\xi\mapsto\pi_\sigma^{1,0}V[\xi]\) in the
\(\mathcal T\)-directions. The latter is compatible with the metric,
since the two types are orthogonal with respect to the fixed Hermitian
form induced by \(\Omega\) on the complexified tangent bundle. These
connections induce a connection on the canonical bundle and hence on
\(\delta\). We take \(\beta(V)\) to be the solution of
\[
 \bar\partial_\sigma\beta(V)=\tfrac{\ii}{2}
    \operatorname{Tr}\nabla^{\rm LC}\big(G(V)\operatorname{Ric}_\sigma\big)
\]
which has integral zero. Here the trace contracts the differentiation
index with the vector index, cf.~\cite[Corollary~5.5 and (17)]{AGL}.
By elliptic regularity this choice depends smoothly on \(\sigma\).
A different choice of the constant adds a scalar one-form to the
connection.

Both connections preserve the subbundle of holomorphic sections.
We recall the cancellation giving this property with our curvature
conventions in Appendix~\ref{sec:preserve}. We shall use the notation
\(\nabla^H\) for either of them. In the
case of \eqref{eq:ordinaryH} we put \(\nabla^r_V=\partial_V\).
We equip \(H^{(k)}\) with the \(L^2\)-Hermitian structure induced by
the metrics on \(L\) and \(E\) and the volume form \(\omega^n/n!\).
We assume neither that the Hitchin connection preserves this Hermitian
structure nor that it is projectively flat.

\subsection{Coherent states}\label{sec:coherent}
Let us now fix a point \(m\in M\). For each \(\sigma\in\mathcal T\)
evaluation at \(m\) determines a linear functional on \(H^{(k)}_\sigma\)
up to a scalar. More precisely, choose unit covectors
\(\alpha\in L_m^*\) and \(\eta_\sigma\in(E_\sigma)_m^*\), taking
\(\eta_\sigma=1\) in the case of the trivial bundle. We define the coherent state
\(e^{(k)}_{m,\sigma}\in H^{(k)}_\sigma\) by
\begin{equation}\label{eq:coherent}
 \ang{s}{e^{(k)}_{m,\sigma}}
     =(\alpha^{\otimes k}\otimes\eta_\sigma)(s(m)),
 \qquad s\in H^{(k)}_\sigma .
\end{equation}
Here the Hermitian structure is linear in the first variable. We have
suppressed the choice of the covectors in the notation, since changing
them only multiplies \(e^{(k)}_{m,\sigma}\) by a scalar of absolute
value one. In the corresponding unit frames \(e^{(k)}_{m,\sigma}\)
is the section \(\Pi^{(k)}_\sigma(\cdot,m)\), where
\(\Pi^{(k)}_\sigma\) is the orthogonal projection onto \(H^{(k)}_\sigma\).

Suppose now that \(\sigma_t\), \(0\leq t\leq1\), is a smooth curve in
\(\mathcal T\). Let
\(P_k(t)\colon H^{(k)}_{\sigma_0}\longrightarrow H^{(k)}_{\sigma_t}\)
be parallel transport along this curve with respect to the Hitchin
connection. We shall compare the two lines in \(H^{(k)}_{\sigma_t}\)
given by
\[
 \C P_k(t)e^{(k)}_{m,\sigma_0}\quad\text{and}\quad
 \C e^{(k)}_{m,\sigma_t}.
\]
In particular we wish to determine how one has to modify the
coherent state associated to \(m\) in order
to obtain a section which is covariantly constant to any given order
in \(k^{-1/2}\).

Let \(\sigma\colon[0,1]\to\mathcal T\) denote the above curve and put
\[
 s_k=\frac{e^{(k)}_{m,\sigma_0}}{\norm{e^{(k)}_{m,\sigma_0}}},
 \qquad u_k(t)=P_k(t)s_k .
\]
Thus \(u_k\) is a covariantly constant section of \(\sigma^*H^{(k)}\)
over \([0,1]\). For each \(t\), \(u_k(t)\) is a global holomorphic
section of \(L^k\otimes E_{\sigma_t}\) over \(M_{\sigma_t}\).

Put \(h=k^{-1/2}\), \(J_t=J_{\sigma_t}\) and
\(\Pi^{(k)}_t=\Pi^{(k)}_{\sigma_t}\). We pull \(u_k(t)\) back by the
Darboux parametrization of Section~\ref{sec:bergman} and identify the
fibers of \(L^k\otimes E_{\sigma_t}\) along each radius by parallel
transport back to \(m\). Let \(\chi\) be a real cutoff function
supported in the coordinate neighborhood and equal to one near \(m\).
For \(\zeta\in T_mM\) we put
\[
 \psi(h,t,\zeta)=h^n\chi(h\zeta)\,u_k(t)(h\zeta),
\]
where the right hand side is defined to be zero if \(h\zeta\) is
outside the coordinate neighborhood. Thus \(\psi(h,t,\cdot)\) is a
Schwartz function on all of \(T_mM\) with values in
\(L_m^k\otimes(E_{\sigma_t})_m\). In the unit frames of
Section~\ref{sec:bergman} we have \(\psi(h,t,\cdot)=R_h^*u_k(t)\),
where \(R_h^*\) is the \(L^2\)-adjoint of \eqref{eq:scaling}.
In these frames we seek the asymptotic expansion
\begin{equation}\label{eq:introexp}
  \psi(h,t,\zeta)\sim\psi_0(t,\zeta)+h\psi_1(t,\zeta)
                         +h^2\psi_2(t,\zeta)+\cdots .
\end{equation}
Here \(\psi(h,\cdot,\cdot)\) and the coefficients \(\psi_r\) belong
to \(C^\infty([0,1],\Sch(T_mM))\), where \(\Sch(T_mM)\) denotes the
space of complex-valued Schwartz functions on \(T_mM\). We take the
expansion in \(L^2(T_mM,\omega_m^n/n!)\), uniformly in \(t\).

Choose complex linear coordinates \(z_t\) on \((T_mM,J_t(m))\)
such that \(\Omega_m=\ii\sum_j\dd z_{t,j}\wedge\dd\bar z_{t,j}\).
The volume form is then \(\pi^{-n}\dd^{2n}z_t\). The leading term
for the normalized coherent state at \(\sigma_t\) is
\(g_t=\exp(-|z_t|^2/2)\).

We observe that the coefficient of the second-order part of the
Hitchin connection is of order \(k^{-1}\), whereas each covariant
differentiation in the \(M\)-directions introduces a factor \(k^{1/2}\)
after the above change of variables. Thus the second-order term
enters already in the equation for \(\psi_0\). We shall see that the
leading term of the parallel translate is of the form
\begin{equation}\label{eq:squeezed}
 \psi_0(t,\zeta)=c(t)\exp\left(-\tfrac12|z_t|^2+
                   \tfrac12 z_t^\trans S(t)z_t\right),
 \qquad S(t)^\trans=S(t),\quad \norm{S(t)}_{\op}<1 .
\end{equation}
In particular the center of the coherent state remains at \(m\),
although the quadratic form in \eqref{eq:squeezed} varies with \(t\).

\subsection{The main result}
By a time-dependent unitary change of the coordinates \(z_t\) we may
assume that
\begin{equation}\label{eq:moving}
 \dot z_t=B_t\bar z_t,\qquad B_t^\trans=B_t .
\end{equation}
Here we differentiate at a fixed real tangent vector. For
\(V=\dot\sigma_t\) we put \(a_t=V'[F](m)\) in the case of
\eqref{eq:ordinaryH} and \(a_t=0\) in the case of \eqref{eq:halfH}.
Let \(\mathcal B_0(t)\) denote the Bargmann projection on \(T_mM\).
Its image consists
of the square integrable functions of the form \(g_t u(z_t)\) with
\(u\) entire. We can now state our main result.

\begin{theorem}\label{thm:hitchin}
For either of the Hitchin connections \eqref{eq:ordinaryH} and
\eqref{eq:halfH} there are unique coefficients \(\psi_r\) as in
\eqref{eq:introexp} such that the parallel translate \(u_k\) of
\(s_k\) satisfies, for all \(N\geq0\),
\begin{equation}\label{eq:expansion}
 \sup_{0\leq t\leq1}
 \left\|u_k(t)-R_h\sum_{r=0}^N h^r\psi_r(t)\right\|_{L^2}
       =O(h^{N+1}).
\end{equation}
The leading term is given by \eqref{eq:squeezed}, where \(S(0)=0\),
\(c(0)=1\) in the chosen frame and
\begin{equation}\label{eq:riccati}
 \dot S=\overline{B_t}-S B_t S,\qquad
 \frac{\dot c}{c}=-a_t-\tfrac12\operatorname{tr}(B_t S).
\end{equation}
For each \(r\), \(\psi_r\) is the product of \(\psi_0\) and a polynomial
of parity \(r\) in the real tangent coordinates. The coefficients of this polynomial are
determined recursively by \eqref{eq:normal}--\eqref{eq:poly}.
Furthermore the holomorphic sections
\[
 v_{N,k}(t)=\Pi^{(k)}_t R_h\sum_{r=0}^N h^r\psi_r(t)
\]
satisfy
\begin{equation}\label{eq:trunc}
 \sup_t\bigl(\norm{v_{N,k}-u_k}+
       \norm{\nabla^H_{\partial_t}v_{N,k}}\bigr)=O(h^{N+1}).
\end{equation}
Both estimates hold after any fixed number of differentiations
of the errors with respect to \(t\), using a smooth identification
of \(E\) along the curve.

More generally, let \(S(0)\) be any fixed symmetric matrix of
operator norm less than one and put
\[
 c(0)=\det(I-S(0)^*S(0))^{1/4},\qquad f_S=\psi_0(0).
\]
Thus \(\norm{f_S}=1\). Given holomorphic polynomials \(p_r\), with
\(p_0=1\), the formal initial coefficients are uniquely determined by
the formal equation \(\mathcal B(0)\psi(0)=\psi(0)\), where
\(\psi(0)=\sum_{r\geq0}h^r\psi_r(0)\) and \(\mathcal B\) is the
projector of Lemma~\ref{lem:projector}, together with
\[
 \mathcal B_0(0)\psi_r(0)=p_r(z_0)f_S .
\]
There exist holomorphic initial sections \(s_k\) satisfying, for every
\(N\geq0\),
\[
 \left\|s_k-R_h\sum_{r=0}^N h^r\psi_r(0)\right\|_{L^2(M)}
       =O(h^{N+1}).
\]
For every sequence satisfying this global initial estimate, the
expansion, evolution equations and estimates above hold for
\(u_k(t)=P_k(t)s_k\). The parity assertion holds provided
\(p_r(-z)=(-1)^rp_r(z)\).
\end{theorem}

For the normalized coherent state the initial polynomials are
determined by the expansion of \(\Pi^{(k)}_{\sigma_0}(\cdot,m)\)
and its normalization. In general they do not vanish for \(r>0\),
as illustrated in Section~\ref{sec:recur}.

The distinction between the local profile \eqref{eq:introexp} and
the global estimate \eqref{eq:expansion} matters for general initial
data. For example, let \(s_{m,k}\) and \(s_{m',k}\) be normalized
coherent states in the initial fiber, with \(m'\) outside the support
of \(\chi\). By off-diagonal decay the normalized sum
\[
 \frac{s_{m,k}+h s_{m',k}}{\norm{s_{m,k}+h s_{m',k}}}
\]
has the same local expansion at \(m\) as
\((1+h^2)^{-1/2}s_{m,k}\). The second peak has norm of order \(h\)
and is invisible to every coefficient of this local expansion.
Hence the global estimate through order one fails for this sum at
\(t=0\).

As a consequence of Theorem~\ref{thm:hitchin} we get the following
formula for the angle between the two lines introduced above.

\begin{corollary}\label{cor:angle}
Let \(J_i=J_{\sigma_i}(m)\), \(i=0,1\). Then
\begin{equation}\label{eq:oddangle}
 \frac{\big|\ang{P_k(1)e^{(k)}_{m,\sigma_0}}{e^{(k)}_{m,\sigma_1}}\big|^2}
      {\norm{P_k(1)e^{(k)}_{m,\sigma_0}}^2\,\norm{e^{(k)}_{m,\sigma_1}}^2}
 =\det\nolimits_{\R}\!\left(\frac{I-J_0J_1}{2}\right)^{-1/2}
      +O(k^{-1}).
\end{equation}
In particular the limit is one if and only if \(J_0=J_1\).
\end{corollary}

The question of the asymptotic behavior of the projections onto the
coherent lines was considered in \cite[\S6]{A07}. We see from
Corollary~\ref{cor:angle} that if the two complex structures at \(m\)
are different, no modification of the normalized coherent state at
\(\sigma_1\) which tends to zero in norm can give the normalized
parallel translate, even up to phase.

\subsection{Relation to previous work}
Let us relate this result to the asymptotic properties of Toeplitz
operators. In \cite[Theorem~6]{A06} we proved, in the moduli space
setting, that parallel transport in the endomorphism bundle takes
the Toeplitz operator associated to a fixed smooth function to the
Toeplitz operator associated to the same function in the final fiber
up to \(O(k^{-1})\) in operator norm. We refer to \cite{A10} for a
review of this result. In \cite[Theorem~1.8]{A12} we constructed the
formal Hitchin connection which describes the covariant derivative
of these operators to all orders.

In the skein-theoretic construction of the quantum representations,
March\'e and Narimannejad \cite{MN} determined the leading term of the
trace of the operator associated to a fixed skein on a closed surface
in terms of the integral of its symbol, cf.~also
\cite[Theorem~1.4]{CM}. For the once-punctured torus and the four-punctured
sphere, March\'e and Paul \cite{MP} showed, under their hypotheses on the
colors of the marked points, that the curve operator associated to
\(\gamma\) is a Toeplitz operator with principal symbol
\(\rho\mapsto-\operatorname{Tr}\rho(\gamma)\). In our case the kernel of the
orthogonal projection onto \(\C e^{(k)}_{m,\sigma}\) is concentrated
at \((m,m)\) on the scale \(k^{-1/2}\). Consequently the asymptotic
expansion for a fixed smooth symbol does not by itself determine
the coefficients in \eqref{eq:introexp}.

For quantization with the metaplectic correction, Charles
\cite[Theorem~7.1]{C07} proved that parallel transport for the
connection obtained by orthogonal projection of \(\nabla^r\) is a
unitary Fourier integral operator. Its principal symbol is the
half-form isomorphism associated to the change of complex structure.
In \cite[Proposition~6.1 and Theorem~6.3]{C16} he showed that the
corresponding Hitchin connection differs from the projected connection
by a one-form with values in Toeplitz operators of order \(k^{-1}\)
and obtained the expansion of the kernel of parallel transport.
Ioos \cite{I} established local expansions of the transport kernel
which apply in particular to the Hitchin connections considered there.

By \eqref{eq:coherent}, fixing the second variable of the kernel of
\(P_k(t)\Pi^{(k)}_{\sigma_0}\) at \(m\) gives precisely
\(P_k(t)e^{(k)}_{m,\sigma_0}\) in the chosen frame. Our purpose here
is to determine the coefficients of this section directly from
\eqref{eq:ordinaryH} and \eqref{eq:halfH}. For this we use the
parameter-dependent Bergman kernel estimates of \cite[\S2]{I}.
The condition of holomorphicity determines the component of each
coefficient orthogonal to the image of \(\mathcal B_0(t)\). The Hitchin
equation then determines the remaining component by a finite system
of ordinary differential equations.

We prove Theorem~\ref{thm:hitchin} and Corollary~\ref{cor:angle} in
Section~\ref{sec:path}. In Section~\ref{sec:curvature} we determine
when the construction can be carried out simultaneously in all
directions in \(\mathcal T\). Finally in Section~\ref{sec:twisted}
we consider the moduli space of flat \(\mathrm{SU}(2)\)-connections
with holonomy \(-\Id\) around a marked point. We compare the coherent
lines in the two quantizations and apply the formula for the angle
between two Gaussians to a fixed point of a Dehn twist.

This paper was written with the assistance of AI.

\section{The asymptotic expansion of the parallel transport}\label{sec:path}

\subsection{The Bergman projection}\label{sec:bergman}
We shall first describe the expansion of the Bergman projection in
the coordinates which we will use in the proof of
Theorem~\ref{thm:hitchin}. Choose a Darboux parametrization of a
neighborhood of \(m\) by a neighborhood of the origin in \(T_mM\),
with differential the identity at the origin. We denote the coordinates
by \(Z\) and use the measure \(\omega_m^n/n!\) on \(T_mM\).

We trivialize \(L\) by parallel transport of the unit vector dual to
\(\alpha\) along the radii. This trivialization is independent of \(t\).
In the case of the metaplectic correction we choose \(\eta_{\sigma_t}\)
at \(m\) to be parallel along the curve with respect to the dual of the
reference connection. We then extend the dual frame radially for each
\(t\). We take the cutoff \(\chi\) to be smooth with compact support in the
coordinate neighborhood which is identically one near \(m\). In the
above trivializations we put
\begin{equation}\label{eq:scaling}
 R_h f(Z)=h^{-n}\chi(Z)f(Z/h),\qquad f\in\Sch(T_mM).
\end{equation}
We extend this section by zero. The Darboux parametrization preserves
the volume form, so
\[
 (R_h^*R_h f)(\zeta)=\chi(h\zeta)^2 f(\zeta).
\]
As \(\chi\) is identically one near the origin, it follows that
\(R_h^*R_h f=f+\rapid\) in \(L^2(T_mM)\), uniformly for \(f\) in
bounded subsets of \(\Sch(T_mM)\). As usual \(\rapid\) means
\(O(k^{-d})\) for all \(d>0\). In particular
\(\ang{R_h f}{R_h g}=\ang f g+\rapid\) for \(f,g\) in such subsets.
This proves the uniqueness assertion in Theorem~\ref{thm:hitchin}.
Since \(\norm{R_h^*}_{\op}\leq\norm{\chi}_\infty\), applying \(R_h^*\)
to \eqref{eq:expansion} gives \eqref{eq:introexp} with an error of
order \(h^{N+1}\) after the term of order \(h^N\).

\begin{lemma}\label{lem:projector}
Suppose that \(f\) and each of its fixed parameter derivatives range
over bounded subsets of \(\Sch(T_mM)\) on compact parameter sets.
Then we have the asymptotic expansion
\[
 \Pi^{(k)}_t R_h f\sim R_h \mathcal B f,\qquad \mathcal B=\sum_{r\geq0}h^r \mathcal B_r(t),
 \qquad \mathcal B^2=\mathcal B.
\]
The kernel of \(\mathcal B_r\) is the product of the kernel of \(\mathcal B_0\) and a
polynomial of parity \(r\). The remainder after the term of order
\(h^N\) is \(O(h^{N+1})\) in \(L^2\), also after any fixed number
of differentiations in the parameters and applications of \(h\nabla\)
in the \(M\)-directions.
\end{lemma}

\begin{proof}
We use \cite[Definition~2.5 and Propositions~2.4 and~2.7]{I}.
The vertical charts there can be taken to be our Darboux charts,
with differential the identity at the center and with radial parallel
frames. Such a chart extends to a smooth family locally in its center.
The fiberwise K\"ahler identity, with
\(\Psi=-\ii\Lambda_\omega R^E\) in the notation of \cite[\S2.1]{I},
identifies the projection in those estimates with the holomorphic
projection for large \(k\). Only smooth dependence on the parameters
is used. To reduce to a compact parameter manifold, one may pull the
family back by a smooth map into a real coordinate ball which is the
identity on a smaller ball and constant outside a larger ball.
This map may be taken on the one-point compactification of the
coordinate space, using a cutoff. A finite cover suffices on compact
parameter sets.

The leading term of the kernel with respect to \(\omega_m^n/n!\) is
\[
 \mathcal B_0(t)(\zeta,\xi)=
 \exp\left(-\tfrac{\pi}{2}|\zeta-\xi|_t^2
             -\pi\ii\omega_m(\zeta,\xi)\right),
 \qquad |\zeta|_t^2=\omega_m(\zeta,J_t(m)\zeta).
\]
Putting \(z=z_t(\zeta)\) and \(w=z_t(\xi)\), this is
\(\exp(-(|z|^2+|w|^2)/2+z^\trans\bar w)\).
The remaining kernels are polynomial multiples of this one with
the stated parity. The factor \(k^n\) cancels the Jacobian \(h^{2n}\).

Here are details on the remainder. Fix the orders of differentiation
and let \(d\) count the spatial derivatives in \cite[(2.23)]{I}.
For \(0<\epsilon<1\), the bound in that estimate for the kernel
divided by \(k^n\), after retaining \(J\) terms, is
\(O(h^{J-d-2\epsilon})\). Allow a further factor \(h^{-b}\) for the
conversion to the prescribed derivatives in our frames, with \(b\)
fixed independently of \(J\). Such a bound follows from the smooth
connection coefficients and the factor \(k\) on the tensor power of
\(L\). Choose \(J\) so large that
\[
                 J-d-2\epsilon-b-2n\ \geq\ N+1 .
\]
The estimate holds for \(|Z|,|Z'|\leq c h^\theta\) with some
\(0<\theta<1\) depending on the chosen orders. The volume of this
ball in the rescaled coordinates is bounded by \(C h^{-2n}\).
Schur's estimate therefore gives an \(O(h^{N+1})\) operator bound
for this remainder.

The part of the input with \(|Z'|\geq c h^\theta/2\) is \(\rapid\)
in all fixed rescaled weighted norms since \(h^{\theta-1}\to\infty\).
For the contribution from the smaller ball to the complement of the
larger one we use \cite[Proposition~2.4]{I}. By compactness the same
kernel estimates give polynomial bounds in \(k\) on \(M\times M\)
for all fixed derivatives. Thus these discarded contributions remain
\(\rapid\) after differentiation.

The Gaussian decay in the difference variable implies that each
\(\mathcal B_j\) acts continuously on \(\Sch(T_mM)\), also after
differentiation in the parameters. The rescaled covariant derivatives
have expansions with polynomial coefficients as shown below. We can
therefore extend the integrals of the model terms to all of \(T_mM\)
and discard the terms of orders \(N+1,\ldots,J-1\) with the asserted
error. Applying the expansion twice, using the \(L^2\) contraction
property of the projection to bound the first remainder, gives
\(\mathcal B^2=\mathcal B\) by uniqueness.
\end{proof}

Setting the second variable equal to zero directly in the kernel
estimate gives the expansion of \(e^{(k)}_{m,\sigma_t}\). The same
choice of \(J\) suffices for the \(L^2\) bound in the remaining
variable after normalization. Since
\(\norm{e^{(k)}_{m,\sigma_t}}^2=\Pi^{(k)}_t(m,m)\) in our frames, the
expansion of \(k^{-n}\norm{e^{(k)}_{m,\sigma_t}}^2\) contains only even
powers of \(h\) and has constant term one. It follows that the leading
term of the normalized coherent state in \eqref{eq:scaling} is \(g_t\)
and that its coefficient of order \(h^r\) has parity \(r\).
The off-diagonal estimates apply also to this kernel column. Its
formal expansion after normalization is fixed by \(\mathcal B\),
since the section itself is fixed by \(\Pi^{(k)}_t\).

\subsection{The Hitchin connection in rescaled coordinates}\label{sec:scaleheat}
Let \(Z^a\) be real Darboux coordinates and let \(e_a\) denote the
corresponding coordinate vectors. Since the curvature of \(L\) is
\(-\ii\Omega\), its connection form in the above trivialization is
\(-\ii\Omega_m(Z,\dd Z)/2\). We denote the connection coefficients
of \(E\) in the \(M\)-directions by \(A_a^E\) and its connection
coefficient along the curve by \(\alpha_t\). All these coefficients
vanish when \(E\) is trivial. For the half-form bundle \(A_a^E(0)=0\), so the term
\(h A_a^E(h\zeta)\) starts at order \(h^2\). Moreover
\begin{equation}\label{eq:mixed}
 \alpha_t(Z)=\int_0^1 R^\delta_{(\sigma_t,sZ)}
       \big((0,Z),(V,0)\big)\,\dd s .
\end{equation}
In fact, the connection form vanishes in the radial direction and
\(\alpha_t(0)=0\). Integrating the curvature along the radius gives
\eqref{eq:mixed} with the convention
\(R(A,B)=[\nabla_A,\nabla_B]-\nabla_{[A,B]}\).

Let us put
\[
 \mathcal D_a=\partial_{\zeta^a}-\tfrac{\ii}{2}\Omega_m(\zeta,e_a),
 \qquad D_a(h)=\mathcal D_a+h A^E_a(h\zeta).
\]
For \(f\in\Sch(T_mM)\) we get
\(h\nabla_a R_h f=R_h D_a(h)f+\rapid\), the error coming from
differentiation of \(\chi\). Since the volume form is constant in our
coordinates, the contracted Christoffel symbols in the divergence
vanish. It follows that \(h^2\Delta^E_G\) is represented by
\[
 \mathcal L(h)=D_a(h)\circ G^{ab}(h\zeta)\circ D_b(h),
\]
where \(G^{ab}(h\zeta)\) acts by multiplication. Writing \(G=G(V)\)
and, in the uncorrected case, \(Y=Y_V\) and \(f=V'[F]\), we get
from \eqref{eq:ordinaryH} and \eqref{eq:halfH} respectively
\begin{align}
 \mathcal H^{\mathrm{ord}}(h)
  &=\partial_t+
    \frac{\mathcal L(h)+2hY^a(h\zeta)D_a(h)+4f(h\zeta)}
         {4+2\lambda h^2},\label{eq:reald}\\
 \mathcal H^\delta(h)
  &=\partial_t+\alpha_t(h\zeta)+\tfrac14\mathcal L(h)
              +\tfrac14 h^2\beta(V)(h\zeta).\label{eq:halfscaled}
\end{align}
The derivative with respect to \(t\) is taken with \(\zeta\) fixed.
By Taylor expansion we obtain in either case a formal differential
operator \(\mathcal H=\sum_{j\geq0}h^j\mathcal H_j\), where
\begin{equation}\label{eq:H0}
 \mathcal H_0=\partial_t+
       \tfrac14 G^{ab}(0)\mathcal D_a\mathcal D_b+a_t.
\end{equation}
In order to compare the two quantizations let us also compute
\(\mathcal H_1\). If we put
\(C_1=\tfrac14\mathcal D_a\circ
      ((\dd G^{ab})_0\zeta)\circ\mathcal D_b\), we have
\begin{align}
 \mathcal H^{\mathrm{ord}}_1
   &=C_1+\tfrac12 Y^a(0)\mathcal D_a+(\dd f)_0\zeta,\label{eq:H1}\\
 \mathcal H^\delta_1
   &=C_1+R^\delta_{(\sigma_t,m)}\big((0,\zeta),(V,0)\big).\label{eq:H1delta}
\end{align}
All derivatives of components are taken in the fixed Darboux
coordinates. We see in particular that the mixed curvature of the
half-form bundle contributes already to the coefficient of
\(k^{-1/2}\), although \(\beta\) first enters at order \(k^{-1}\).

For \(j>0\), \(\mathcal H_j\) is a differential operator on \(T_mM\)
of order at most two with polynomial coefficients. It changes parity
by \(j\) modulo two, since both \(\mathcal D_a\) and multiplication
by \(\zeta^a\) change parity. The Taylor remainder after \(h^N\)
applied to a Schwartz function is bounded by \(h^{N+1}\) times a
finite sum of its Schwartz seminorms. By Lemma~\ref{lem:projector}
the expansion of the Bergman projection can be differentiated twice
in the rescaled coordinates. We may therefore apply the expansion
of \(\mathcal H\) to that of \(\mathcal B\).

Since the Hitchin connection preserves the holomorphic subbundle,
we have for any smooth family \(f\) of Schwartz functions
\[
 (I-\Pi^{(k)}_t)\nabla^H_{\partial_t}\big(\Pi^{(k)}_t R_h f\big)=0 .
\]
Expanding this identity in powers of \(h\) we get
\begin{equation}\label{eq:compat}
 (I-\mathcal B)\mathcal H \mathcal B=0 .
\end{equation}
We emphasize that the differentiation with respect to \(t\) in
\(\mathcal H\) also acts on \(\mathcal B\).

\subsection{The leading term}\label{sec:heat}
Let us first verify \eqref{eq:moving}. With respect to any smooth
choice of the above complex linear coordinates we can write
\(\dot z_t=A_tz_t+B_t\bar z_t\). Differentiating the expression for
\(\Omega_m\) we see that \(A_t^*=-A_t\) and \(B_t^\trans=B_t\).
By a unitary change of coordinates depending on \(t\) we can thus
arrange that \(A_t=0\). Differentiating
\(\dd z_t\circ J_t=\ii\dd z_t\) and evaluating on a vector of type
\((0,1)\) we get \((\dot J_t)^i{}_{\bar j}=2\ii(B_t)_{ij}\).
By holomorphicity of the family this component of \(\dot J_t\) is
\(V'[J]\). Since \(\Omega_{i\bar j}=\ii\delta_{ij}\), we conclude
that \(G^{ij}(0)=2(B_t)_{ij}\).

We write \(z=z_t\), \(B=B_t\) and
\(B:\partial_z^2=\sum B_{ij}\partial_{z_i}\partial_{z_j}\).
For \(g_tu(t,z_t)\) in the image of \(\mathcal B_0(t)\) we claim that
\begin{equation}\label{eq:fock}
 g_t^{-1}\mathcal H_0(g_t u)=
 \left(\left.\partial_t\right|_z+\tfrac12 B:\partial_z^2
       -\tfrac12 z^\trans\bar B z+a_t\right)u .
\end{equation}
Indeed \(\mathcal D_{z_i}=\partial_{z_i}-\bar z_i/2\), so that
\(g_t^{-1}\mathcal D_{z_i}g_t=\partial_{z_i}-\bar z_i\) as operators.
Differentiating at fixed \(\zeta\) and expanding the spatial
operator separately, we obtain
\[
 \begin{aligned}
 g_t^{-1}\partial_t(g_tu)
   &=\left.\partial_t u\right|_z+(B\bar z)\cdot\partial_z u
        -\tfrac12(\bar z^\trans B\bar z+z^\trans\bar B z)u,\\
 \tfrac14 g_t^{-1}G^{ab}(0)\mathcal D_a\mathcal D_b(g_tu)
   &=\tfrac12 B:\partial_z^2u-(B\bar z)\cdot\partial_z u
        +\tfrac12\bar z^\trans B\bar z\,u .
 \end{aligned}
\]
The terms involving \(\bar z\) cancel, proving \eqref{eq:fock}.
Substituting
\(u=c\exp(z^\trans S z/2)\) and equating the quadratic and constant
terms to zero gives precisely \eqref{eq:riccati}.

To see that the solution exists on the whole interval we write
\(z_t=A z_0+C\bar z_0\), where \(A\) and \(C\) depend on \(t\), and
put
\[
 X_t=A+C S(0),\qquad Y_t=\bar C+\bar A S(0).
\]
By \eqref{eq:moving} we have \(\dot X_t=B_tY_t\) and
\(\dot Y_t=\overline{B_t}X_t\). Using the symmetry of \(B_t\) and
\(S(0)\) we get by differentiation
\[
 X_t^*X_t-Y_t^*Y_t=I-S(0)^*S(0)>0,\qquad
 X_t^\trans Y_t=Y_t^\trans X_t .
\]
In particular \(X_t\) is invertible. It follows that
\begin{equation}\label{eq:graph}
 S(t)=Y_t X_t^{-1}=(\bar C+\bar A S(0))(A+C S(0))^{-1}
\end{equation}
is symmetric and satisfies the first equation in \eqref{eq:riccati}.
Moreover,
\[
 I-S(t)^*S(t)=(X_t^{-1})^*(I-S(0)^*S(0))X_t^{-1}>0.
\]
Thus \(\norm{S(t)}_{\op}\) is bounded away from one on the whole
interval, giving uniform Gaussian decay with all fixed derivatives.
Since \(\dot X_t X_t^{-1}=B_tS(t)\), we get
from the second equation that
\[
 c(t)=c(0)\exp\left(-\int_0^t a_s\,\dd s\right)(\det X_t)^{-1/2},
\]
where we take the continuous square root which is one at \(t=0\).

For a complex symmetric matrix \(S\) of norm less than one let
\[
 \Phi_{S,t}(z)=g_t(z)\exp(z^\trans S z/2).
\]
By the Takagi factorization a unitary congruence puts \(S\) in
diagonal form with its singular values on the diagonal. A singular
value \(s\) contributes the factor
\(((1-s)(1+s))^{-1/2}\) to the squared norm. Hence
\[
 \norm{\Phi_{S,t}}^2=\det(I-S^*S)^{-1/2},\qquad
 \norm{\psi_0(t)}^2=\norm{\psi_0(0)}^2
       \exp\left(-2\int_0^t\operatorname{Re}a_u\,\dd u\right).
\]
In the second equality the factor \(|\det X_t|\) from the Gaussian
integral cancels the one from \(|c(t)|^2\).

There is a simple interpretation of \eqref{eq:graph}. Considering
\(z\) and \(\bar z\) as independent coordinates on \(T_mM\otimes\C\)
we have
\[
 \{\bar z_t=S(t)z_t\}=\{\bar z_0=S(0)z_0\}.
\]
Thus the complex Lagrangian subspace associated to the leading term
of the parallel translate is independent of \(t\). For the coherent
state \(e^{(k)}_{m,\sigma_t}\) the corresponding subspace is
\(T_m^{1,0}M_{\sigma_t}\). For the corresponding construction
in linear quantization with half-forms we refer to Charles
\cite[Appendix~A]{C10}, who gives the Gaussian kernel of the map
between the Bargmann spaces associated to two positive polarizations.

\begin{example}
On one symplectic plane take real coordinates \(q,p\) with
\(\Omega_m=2\,\dd q\wedge\dd p\) and put
\(z_t=e^t q+\ii e^{-t}p\). We have \(B_t=1\), \(A=\cosh t\) and
\(C=\sinh t\). For \(S(0)=0\), after removing the scalar
\(\exp(-\int_0^t a_s\,\dd s)\) and taking \(c(0)=1\), we obtain
\begin{equation}\label{eq:plane}
 \psi_0(t)=\frac{g_t}{\sqrt{\cosh t}}\,
                \exp\left(\tfrac12\tanh(t)\,z_t^2\right).
\end{equation}
Writing \(z_t=u+\ii v\) and \(s=\tanh t\), we see that
\[
 |\psi_0(t)|^2=\frac{1}{\cosh t}
     \exp\bigl(-(1-s)u^2-(1+s)v^2\bigr).
\]
For \(t>0\) the width increases in the \(u\)-direction and decreases
in the \(v\)-direction relative to \(g_t\). Both widths are of order
\(h\) in the original coordinates. By angular integration we get
\(\ang{\psi_0(t)}{g_t}=(\cosh t)^{-1/2}\). Furthermore
\[
 \frac{\psi_0(t)}{g_t}
 =\frac{1}{\sqrt{\cosh t}}\sum_{j=0}^\infty
      \frac{(\tanh t)^j}{2^j j!}\,z_t^{2j}.
\]
For fixed \(t\ne0\) all even degrees occur in the leading term.
If we let \(t=h\tau\) for fixed \(\tau\), this quotient is
\(1+\tfrac12 h\tau z_t^2+O(h^2)\) on compact sets.
\end{example}

\subsection{The higher order terms}\label{sec:recur}
In the following computation we use \(\psi\) to denote the formal
series \(\sum_{r\geq0}h^r\psi_r\) on the right hand side of
\eqref{eq:introexp}. We shall now solve the equations
\begin{equation}\label{eq:both}
 \mathcal B\psi=\psi,\qquad \mathcal H\psi=0
\end{equation}
as formal power series in \(h\) with the initial conditions of
Theorem~\ref{thm:hitchin}. Having determined \(\psi_0\), suppose
inductively that we have determined \(\psi_j\) for \(j<r\). We put
\begin{equation}\label{eq:normal}
 N_r=\sum_{j=1}^r \mathcal B_j\psi_{r-j},\qquad
 \psi_r=N_r+\phi_r,\qquad \mathcal B_0\phi_r=\phi_r .
\end{equation}
The first equation in \eqref{eq:both} gives
\((I-\mathcal B_0)\psi_r=N_r\). To see that \(\mathcal B_0N_r=0\) we simply take
the coefficient of \(h^r\) in \(\mathcal B(\mathcal B-I)\sum_{j<r}h^j\psi_j=0\).
The second equation in \eqref{eq:both} becomes
\begin{equation}\label{eq:force}
 \mathcal H_0\phi_r=F_r,\qquad
 F_r=-\mathcal H_0 N_r-\sum_{j=1}^r\mathcal H_j\psi_{r-j}.
\end{equation}
We claim that \(\mathcal B_0F_r=F_r\). In fact, if we put
\(\widetilde\psi=\sum_{j<r}h^j\psi_j+h^rN_r\), we have modulo
\(h^{r+1}\) that
\[
 \mathcal B\widetilde\psi=\widetilde\psi,\qquad
 \mathcal H\widetilde\psi=-h^rF_r .
\]
The claim now follows from \eqref{eq:compat}.

Let us verify that \(N_r\) and \(F_r\) are polynomial multiples of
\(\psi_0\). For the differential operators \(\mathcal H_j\) this
follows directly from their expressions. By Lemma~\ref{lem:projector}
the kernels of \(\mathcal B_j\) are sums of products of monomials in the two
variables and the kernel of \(\mathcal B_0\). In the variable of integration
we use the identity
\[
 \mathcal B_0(\bar z^\alpha g_t u)=g_t\partial_z^\alpha u ,
\]
where \(u\) is the product of a holomorphic polynomial and
\(\exp(z^\trans S(t)z/2)\). The identity follows by integration by
parts, since \(\norm{S(t)}_{\op}<1\). This proves the assertion by
induction. As \(\mathcal B_0F_r=F_r\), we have in particular that
\(b_r=F_r/\psi_0\) is a holomorphic polynomial.

Writing \(\phi_r=\psi_0p_r(t,z)\), where \(p_r(0,z)=p_r(z)\) is
prescribed, we get from \eqref{eq:fock} and \eqref{eq:riccati} that
\begin{equation}\label{eq:poly}
 \left.\partial_t p_r\right|_z
 +\tfrac12 B_t:\partial_z^2p_r
 +(B_t S(t)z)\cdot\partial_zp_r=b_r(t,z).
\end{equation}
The operator on the left preserves the space of polynomials of degree
at most \(d\) for any \(d\). By the above construction we can choose
\(d\) which bounds the degrees of both \(p_r(0,z)\) and \(b_r(t,z)\)
for all \(t\). Hence \eqref{eq:poly} is a finite system of linear
ordinary differential equations and has a unique smooth solution.
The assertion concerning parity follows by induction.

For example, in the case of the coherent state the first step of
the recursion gives
\[
 N_1=\mathcal B_1\psi_0,\qquad
 b_1=-\psi_0^{-1}
       \big(\mathcal H_0(\mathcal B_1\psi_0)+\mathcal H_1\psi_0\big).
\]
Thus already in computing \(\psi_1\) we need both the variation of
the holomorphicity condition and the coefficient given in
\eqref{eq:H1} or \eqref{eq:H1delta}. In particular the derivative of
\(\mathcal B_1\) can contribute even when \(p_1(0,z)=0\).

There is also a way of computing \(N_r\) directly from the
holomorphicity equation. In a smooth local frame of the
\((0,1)\)-vectors whose value at \(m\) is \(\partial_{\bar z_j}\),
write the rescaled system \(h\nabla^{0,1}\) as
\(\bar D(h)=\sum_{j\geq0}h^j\bar D_j\). As
\(\nabla^{0,1}\Pi^{(k)}_t=0\), Lemma~\ref{lem:projector} gives
\(\bar D(h)\mathcal B=0\). Applying this identity to
\(\widetilde\psi\) above gives
\[
 \bar D_0 N_r=-\sum_{j=1}^r\bar D_j\psi_{r-j},\qquad
 \mathcal B_0 N_r=0 .
\]
Since \(\bar D_0(\psi_0 p)=\psi_0\bar\partial_z p\), we may integrate
a polynomial system in the variables \(\bar z_j\), then subtract
the Bargmann projection of the resulting solution. Existence follows
from \eqref{eq:normal}, and the second equation gives uniqueness
since the kernel of \(\bar D_0\) in \(L^2\) is the Bargmann space.

\smallskip
\noindent\emph{Initial polynomials on the projective line.}
Consider \(L=\mathcal O(1)\) on \(\mathbb{CP}^1\) with
\[
 \Omega=\frac{\ii\,\dd w\wedge\dd\bar w}{(1+|w|^2)^2},
 \qquad z=\frac{w}{\sqrt{1+|w|^2}} .
\]
Thus \(\Omega=\ii\,\dd z\wedge\dd\bar z\). In the radial unit frame
the normalized coherent state at zero is
\(\sqrt{k+1}(1-|z|^2)^{k/2}\). Indeed, in the standard holomorphic
frame the constant monomial is orthogonal to the kernel of evaluation,
and integration over the unit \(z\)-disk gives its squared norm
\(1/(k+1)\). With \(z=h\zeta\), \(x=|\zeta|^2\) and \(g=e^{-x/2}\),
the rescaled coefficient near zero is
\[
 \sqrt{1+h^2}(1-h^2x)^{1/(2h^2)}
 =g\left[1+h^2\left(\tfrac12-\tfrac{x^2}{4}\right)
   +h^4\left(-\tfrac18-\tfrac{x^2}{8}-\tfrac{x^3}{6}
                            +\tfrac{x^4}{32}\right)+O(h^6)\right]
\]
on compact sets. Since \(\mathcal B_0(x^jg)=j!\,g\), this gives
\(p_2=0\) and \(p_4=-5/8\) in Theorem~\ref{thm:hitchin}.

We shall need the following observation. Suppose \(v,w\) are Schwartz
functions in the image of \(\mathcal B_0(t)\) satisfying
\(\mathcal H_0 v=\mathcal H_0 w=0\). Then
\begin{equation}\label{eq:modelmetric}
 \frac{\dd}{\dd t}\ang v w=-2\operatorname{Re}(a_t)\ang v w .
\end{equation}
Indeed, \(\mathcal D_{z_j}^*=-\mathcal D_{\bar z_j}\) and
\(\mathcal D_{\bar z_j}\) vanishes on the image of \(\mathcal B_0(t)\).
The formula follows by differentiating the inner product in the
fixed real coordinates and integrating by parts in \eqref{eq:H0}.
This also proves uniqueness for \eqref{eq:force} in the image of
\(\mathcal B_0\) on Schwartz functions without any polynomial assumption.

\subsection{Estimates for the parallel transport}\label{sec:est}
We denote by \(P_k(t,s)\) parallel transport from \(\sigma_s\) to
\(\sigma_t\) along the given curve, so that \(P_k(t)=P_k(t,0)\).

\begin{lemma}\label{lem:energy}
For either Hitchin connection the operators \(P_k(t,s)\) and their
inverses are uniformly bounded in \(k\) on compact families of smooth
curves. Furthermore, for any smooth section \(u\) of \(H^{(k)}\),
\begin{equation}\label{eq:weak}
 \|\nabla^H_V u\|\leq\|\nabla^r_V u\|+C\|u\|
\end{equation}
where \(C\) can be chosen uniformly for bounded \(V\) over compact
subsets of \(\mathcal T\).
\end{lemma}

\begin{proof}
For \(u,v\in H^{(k)}_\sigma\) and \(Y\) of type \((1,0)\) we have
\[
 \ang{\Delta_G^E u}v=0,\qquad
 \ang{\nabla_Y u}v=-\ang{(\operatorname{div}Y)u}v .
\]
In fact, since \(v\) is holomorphic, a derivative of type \((1,0)\)
of the pointwise Hermitian product differentiates only its first
argument. Both identities now follow by integrating a divergence
over \(M\). Thus, writing \(\Pi=\Pi^{(k)}_\sigma\), we get
\[
 \Pi(\nabla^H_V-\nabla^r_V)u=\Pi(b_{k,V}u),\qquad
 b_{k,V}=
 \begin{cases}
  \dfrac{4kV'[F]-2\operatorname{div}Y_V}{4k+2\lambda}
       &\text{in \eqref{eq:ordinaryH}},\\[6pt]
  \dfrac{\beta(V)}{4k}&\text{in \eqref{eq:halfH}}.
 \end{cases}
\]
Since \(\nabla^H_Vu\) is holomorphic and
\(\|b_{k,V}\|_\infty\leq C\), this proves \eqref{eq:weak}.
If \(\nabla^H_{\partial_t}u=r\), the compatibility of \(\nabla^r\)
with the Hermitian structure gives
\[
 \left|\frac{\dd}{\dd t}\|u\|^2\right|
       \leq 2C\|u\|^2+2\|u\|\|r\|.
\]
Applying Gronwall's inequality in both directions for \(r=0\)
proves the lemma.
\end{proof}

\begin{proof}[Proof of Theorem~\ref{thm:hitchin}]
For fixed \(N\) let \(v_{N,k}\) be as in the statement of the
theorem. By Lemma~\ref{lem:projector} and \eqref{eq:both} we have
\begin{equation}\label{eq:resid}
 v_{N,k}-R_h\sum_{r=0}^N h^r\psi_r=O(h^{N+1}),\qquad
 \nabla^H_{\partial_t} v_{N,k}=O(h^{N+1}).
\end{equation}
For the second estimate we apply the expansion of \(\mathcal H\mathcal B\)
to the finite sum. Since only two rescaled covariant derivatives
occur, we get the same order of the error. Both estimates hold after
any fixed number of differentiations with respect to \(t\). For the
normalized coherent state the estimate at \(t=0\) follows from the
expansion of the Bergman kernel in Section~\ref{sec:bergman}.

For the general initial condition we choose an asymptotic sum of
\(\sum h^r\psi_r(0)\) in \(\Sch(T_mM)\) and apply \(\Pi^{(k)}_0 R_h\)
to it. To obtain such a sum we multiply the term of degree \(r>0\)
by a cutoff function of \(h\) with values in \([0,1]\) which is one
near zero and supported where the first \(r\) seminorms of the term
are bounded by \(2^{-r}h^{r/2}\). In each fixed seminorm the sum of
all sufficiently late terms, with \(r\geq 2N+2\), is then
\(O(h^{N+1})\), as are the finitely many intervening terms of
degree greater than \(N\). Since \(\mathcal B\psi=\psi\), the projection
preserves this expansion.

For these initial sections, or any holomorphic initial sections satisfying
\eqref{eq:expansion} at \(t=0\) to all orders with the same coefficients,
put \(\varepsilon_N=v_{N,k}-u_k\) and
\(r_N=\nabla^H_{\partial_t}v_{N,k}\). We have
\[
 \varepsilon_N(t)=P_k(t,0)\varepsilon_N(0)+
                 \int_0^t P_k(t,s)r_N(s)\,\dd s .
\]
Both \(\varepsilon_N(0)\) and \(r_N(s)\) are \(O(h^{N+1})\) in
the global \(L^2\)-norm, uniformly in \(s\). Lemma~\ref{lem:energy}
therefore gives \(\sup_t\|\varepsilon_N(t)\|=O(h^{N+1})\).
Together with \eqref{eq:resid} this proves \eqref{eq:expansion}
and \eqref{eq:trunc} in norm.

It remains to consider the derivatives with respect to \(t\).
Using smooth unitary identifications of \(E\) along the curve we
can write
\[
 \partial_t\varepsilon_{N'}=-L_{k,t}\Pi^{(k)}_t\varepsilon_{N'}+r_{N'},
 \qquad L_{k,t}=\nabla^H_{\partial_t}-\partial_t .
\]
By the kernel estimates used in the proof of Lemma~\ref{lem:projector},
the operators \(L_{k,t}\Pi^{(k)}_t\) and all their fixed parameter
derivatives have polynomial bounds in \(k\) on the ambient \(L^2\)
space. Hence for each \(j\) induction gives
\[
 \sup_t\|\partial_t^j\varepsilon_{N'}(t)\|
       =O(k^{D_j}h^{N'+1})
\]
with \(D_j\geq0\) independent of \(N'\). Choose \(N'\geq N+2D_j\).
By Lemma~\ref{lem:projector} each of the finitely many terms
\(h^r\Pi^{(k)}_t R_h\psi_r\) with \(N<r\leq N'\) is \(O(h^r)\)
also after \(j\) differentiations. Subtracting these terms and using
\eqref{eq:resid} proves the assertion.
\end{proof}

\begin{remark}\label{rem:smooth}
Suppose that the curve depends smoothly on a finite number of
additional real parameters. Assume that the initial coefficients
depend smoothly on these parameters in \(\Sch(T_mM)\), that
\eqref{eq:expansion} at \(t=0\) holds locally uniformly with all
parameter derivatives and that \(\norm{S(0)}_{\op}\) is locally
bounded away from one. Then \eqref{eq:expansion} and \eqref{eq:trunc}
hold locally uniformly with all mixed derivatives in \(t\) and
the parameters.

Let us first check the smooth dependence of the formal coefficients.
Choose the moving coframes smoothly in the parameters. If for each
\(r\) the degrees of the initial polynomials \(p_r\) are locally
bounded, the assertion follows immediately from \eqref{eq:graph}
and the finite systems \eqref{eq:poly}. For the general case we give
an estimate independent of these degrees. In the moving coordinates
of \eqref{eq:fock} put
\[
 Q_t=\tfrac12 B_t:\partial_z^2-\tfrac12 z^\trans\overline{B_t}z,\qquad
 E_d(u)^2=\sum_{|W|\leq d}\norm{g_t W u}_{L^2}^2 ,
\]
where \(W\) runs through all products of at most \(d\) factors
\(z_i,\partial_{z_i}\), including the identity. For entire \(u\) with
\(g_tu\) Schwartz these norms induce the Schwartz topology of
\(g_tu\). Indeed, upon differentiating \(g_tu\) the derivatives
of \(g_t\) introduce only polynomial factors, and
\(|\bar z_i|=|z_i|\). Thus the \(E_d\) control all weighted
Sobolev norms of \(g_tu\), and the converse follows by conjugating
\(\partial_{z_i}\) by \(g_t\).

In the holomorphic space with measure
\(\pi^{-n}e^{-|z|^2}\dd^{2n}z\), the adjoint of \(\partial_{z_i}\)
is multiplication by \(z_i\). Hence \(Q_t\) is skew-symmetric on
the above domain. Since
\[
 [Q_t,z_i]=\sum_j(B_t)_{ij}\partial_{z_j},\qquad
 [Q_t,\partial_{z_i}]=\sum_j\overline{(B_t)_{ij}}z_j ,
\]
the commutator with \(W\) is a linear combination of products of
the same length. Applying \(W\) to
\((\partial_t|_z+Q_t+a_t)u=b\), taking inner products with \(Wu\)
and summing, we obtain by Gronwall's inequality
\[
 \sup_t E_d(u(t))\leq C_d\left(E_d(u(0))+\int_0^1 E_d(b(t))\,\dd t\right)
\]
uniformly on compact parameter sets.

Write \(A_\rho=Q_t+a_t\) at parameter \(\rho\). A parameter
difference of \(A_\rho\) is bounded from \(E_{d+2}\) to \(E_d\)
by a constant times the parameter increment. Applying the estimate
to differences of solutions first gives continuity in every \(E_d\)
for continuous data and right hand sides. For a difference quotient
\(\delta_\eta\) in one parameter direction \(e\) we have
\[
 (\partial_t|_z+A_\rho)\delta_\eta u_\rho
       =\delta_\eta b_\rho-(\delta_\eta A_\rho)u_{\rho+\eta e}.
\]
For smooth initial data and smooth \(b\) the right hand side
converges in every \(E_d\), by continuity of \(u\) in \(E_{d+2}\).
The estimate applied to the difference of two such quotients shows
that they are Cauchy in every \(E_d\), uniformly in \(t\) and locally
uniformly in \(\rho\). Passing to the limit in the integrated
equation and iterating proves smooth parameter dependence. Time
derivatives follow from the equation itself. Applying this argument
to \(u=\phi_r/g_t\), \(b=F_r/g_t\) in \eqref{eq:force} proves the
assertion by induction on \(r\), since the operators entering
\(N_r\) and \(F_r\) act continuously on smooth Schwartz families.
Consequently \eqref{eq:resid} holds with all these derivatives.

Finally put \(\varepsilon=\varepsilon_{N'}\), \(\Pi=\Pi^{(k)}_t\) and
\(L=L_{k,t}\). Differentiating \(\varepsilon=\Pi\varepsilon\) in the
additional parameters we see that \((I-\Pi)\partial^\alpha\varepsilon\)
is a sum of derivatives of \(\Pi\) applied to derivatives of
\(\varepsilon\) of lower order. For \(y=\Pi\partial^\alpha\varepsilon\)
and \(r=(\partial_t+L\Pi)\varepsilon\) we get
\[
 \nabla^H_{\partial_t}y
 =\Pi\partial^\alpha r-\Pi[\partial^\alpha,L\Pi]\varepsilon
       +\Pi(\partial_t\Pi)(I-\Pi)\partial^\alpha\varepsilon .
\]
Here we have used that \(\nabla^H_{\partial_t}y\) is holomorphic and
that \(\Pi(\partial_t\Pi)\Pi=0\). Apart from the derivative of \(r\),
the right hand side only involves lower order derivatives of
\(\varepsilon\) with polynomially bounded coefficients. Applying
Lemma~\ref{lem:energy} inductively and then using the equation for
\(\partial_t\varepsilon\) for the mixed derivatives, we again lose at
most a fixed power of \(k\), which we compensate for by increasing
\(N'\) as above.
\end{remark}

\subsection{The angle between two Gaussian lines}\label{sec:angle}
Fix a common coframe at time \(t\), and let \(S_1,S_2\) be complex
symmetric matrices of operator norm less than one. For the Gaussians
\(\Phi_{S_j,t}\) of Section~\ref{sec:heat} we have
\begin{equation}\label{eq:twographs}
 \frac{|\ang{\Phi_{S_1,t}}{\Phi_{S_2,t}}|^2}
      {\norm{\Phi_{S_1,t}}^2\norm{\Phi_{S_2,t}}^2}
   =\frac{\sqrt{\det(I-S_1^*S_1)\det(I-S_2^*S_2)}}
             {|\det(I-S_2^*S_1)|}.
\end{equation}
Indeed, writing \(z=x+\ii y\) and \(Z=(I\ \ \ii I)\), the inner
product is the integral with respect to \(\pi^{-n}\dd x\,\dd y\) of
\[
 \exp\left(-|z|^2+\tfrac12 z^\trans S_1 z+
                    \tfrac12\bar z^\trans\bar S_2\bar z\right).
\]
The negative of the quadratic form in the exponent has matrix
\(H=I-\tfrac12(Z^\trans S_1Z+\bar Z^\trans\bar S_2\bar Z)\)
in the real variables. Its real part is positive definite.
Using \(\det(I-UV)=\det(I-VU)\), \(ZZ^\trans=0\) and
\(Z\bar Z^\trans=2I\), we get
\[
 \det H=\det\begin{pmatrix} I&-S_1\\ -\bar S_2&I\end{pmatrix}
       =\det(I-S_2^*S_1).
\]
The real Gaussian integral, continued from \(S_1=S_2=0\), equals
\((\det H)^{-1/2}\). Division by the norms gives
\eqref{eq:twographs}. The right hand side is positive, and is one
precisely when \(S_1=S_2\), by the equality case of Cauchy--Schwarz.

We take the angle between two complex lines to lie in \([0,\pi/2]\).
For two sequences with global expansions \eqref{eq:expansion} in
the same final fiber, centered at \(m\) with leading terms nonzero
multiples of \(\Phi_{S_1,t}\) and \(\Phi_{S_2,t}\), the right hand side
of \eqref{eq:twographs} is the limit of their squared cosine.
This follows from \eqref{eq:scaling} and the order zero estimate.
If both expansions obey the parity rule, the order one estimate
improves the error in the squared cosine to \(O(k^{-1})\).

\begin{proof}[Proof of Corollary~\ref{cor:angle}]
Consider the two metrics \(\gamma_i=\omega_m(\cdot,J_i\cdot)\) on
\(T_mM\). The endomorphism \(\gamma_0^{-1}\gamma_1=-J_0J_1\) is
symplectic, positive and self-adjoint with respect to \(\gamma_0\).
Thus \(J_0\) interchanges the eigenspaces corresponding to reciprocal
eigenvalues. On the eigenspace with eigenvalue one choose a unitary
basis. Pairing the other eigenspaces by \(J_0\) and scaling the real
coordinates so that \(\Omega_m=2\sum_j\dd q_j\wedge\dd p_j\), we can
choose unitary coframes at the two endpoints such that
\[
 z_{0,j}=q_j+\ii p_j,\qquad
 z_{1,j}=e^{r_j}q_j+\ii e^{-r_j}p_j ,
\]
where the eigenvalues are \(e^{\pm 2r_j}\), \(r_j\geq0\).
The graph in \eqref{eq:graph} is independent of the choice of
coframe. Since \(z_{1,j}=\cosh(r_j)z_{0,j}+\sinh(r_j)\bar z_{0,j}\),
we get as in \eqref{eq:plane} that the normalized leading term of
the parallel translate is, up to phase,
\[
  \left(\prod_j(\cosh r_j)^{-1/2}\right)
   g_1\exp\!\left(\tfrac12\sum_j \tanh(r_j)z_{1,j}^2\right).
\]
Taking the inner product with \(g_1\) picks out the constant term
of the holomorphic factor. Hence the limit in \eqref{eq:oddangle} is
\[
 \prod_j(\cosh r_j)^{-1}
 =\det\nolimits_{\R}\!\left(\frac{I-J_0J_1}{2}\right)^{-1/2},
\]
since \((1+e^{2r})(1+e^{-2r})/4=\cosh^2 r\). By parity the terms
of order \(h\) in all the inner products vanish, and by
Lemma~\ref{lem:energy} the norm of the parallel translate of the
normalized coherent state is bounded from below. Using
\eqref{eq:expansion} through order one therefore gives the error
\(O(k^{-1})\) in the squared cosine. Finally all the \(r_j\)
vanish if and only if the two metrics coincide.
\end{proof}

We observe that the same determinant occurs in the description of
the quantum propagator by Charles and Le Floch
\cite[\S1.2, (5)--(6)]{CLF}. Indeed, let
\(g\colon(T_mM,J_0)\longrightarrow(T_mM,J_1)\) be the identity on the
underlying real symplectic vector space. In the above coordinates
its complex linear part \(g^{1,0}\) is diagonal with entries
\(\cosh r_j\). Hence the limit in \eqref{eq:oddangle} is
\(\lvert\det_{\C}g^{1,0}\rvert^{-1}\), which is the norm of the map
\(K(g)\) between the canonical lines in their notation.

\smallskip
\noindent\emph{An example in complex dimension two.}
To illustrate \eqref{eq:graph} when the infinitesimal transformations
do not commute, write \([a,b,c]\) for the symmetric matrix with
diagonal entries \(a,c\) and off-diagonal entry \(b\). Consider
\(B_t=B^{(0)}+t B^{(1)}\) in the linear model, with
\[
 \begin{aligned}
  100 B^{(0)}&=[32+25\ii,-21+37\ii,-29+16\ii],\\
  100 B^{(1)}&=[-13+42\ii,28-19\ii,40+14\ii].
 \end{aligned}
\]
Put \(H_j=\left(\begin{smallmatrix}0&B^{(j)}\\
\overline{B^{(j)}}&0\end{smallmatrix}\right)\), \(j=0,1\).
Then \([H_0,H_1]\ne0\). The coefficients of the change of coframe
\[
 \begin{pmatrix} A&C\\\bar C&\bar A\end{pmatrix}
    =\sum_{\nu\geq0}t^\nu U_\nu
\]
are given by
\(U_{-1}=0,\ U_0=I,\ (\nu+1)U_{\nu+1}=H_0U_\nu+H_1U_{\nu-1}\).
Both \(H_j\) have operator norm less than one, as follows by bounding
\(\norm{B^{(j)}}_{\op}\) by its Frobenius norm. For the analytic
continuation of the solution of \(U'=(H_0+tH_1)U\), \(U(0)=I\),
integration along radii gives \(\norm{U(t)}_{\op}\leq e^4\) on
\(|t|=2\). Thus the tail at \(t=1\) after
degree \(60\) is at most \(e^4\,2^{-60}\) by Cauchy's estimate.
For \(S(0)=0\), the squared overlap with the final vacuum is
\(1/|\det A(1)|\simeq 0.79195205768213\). The real determinant
in \eqref{eq:oddangle} gives the same value. If a second Gaussian with
\(100S(0)=[10+8\ii,-19+23\ii,12-11\ii]\) is transported along the
same path, \eqref{eq:twographs} gives the squared overlap between
the two transported Gaussians as \(0.88764281104507\) to the indicated
precision. This equals their initial squared overlap, in accordance
with \eqref{eq:modelmetric}. As a numerical check, integrating
the Riccati equation \eqref{eq:riccati} directly for each initial
matrix gives a final matrix differing from \eqref{eq:graph} by less
than \(10^{-14}\) in Frobenius norm in both cases.

\section{Parallel transport of coherent lines}\label{sec:curvature}

So far we have considered the parallel transport of a coherent state
along a given curve. We shall now consider the question of extending
the line spanned by \(e^{(k)}_{m,\sigma_0}\) to a line subbundle of
\(H^{(k)}\) which is preserved by the Hitchin connection to all
orders in \(k^{-1}\). The criterion we obtain applies to any choice
of the initial line.

Let \(D\) be a coordinate ball in \(\mathcal T\) centered at
\(\sigma_0\), which we identify with \(0\) in these coordinates.
We assume \(H^{(k)}\) is defined over \(D\) for all sufficiently
large \(k\), as is automatic if \(D\) is relatively compact.
Throughout this section \(\partial_i\) denotes differentiation in
a real coordinate direction.
Denote by \(P_k(\sigma)\) the parallel transport along the radius
from \(0\) to \(\sigma\). In the resulting trivialization of
\(H^{(k)}\) the curvature of the Hitchin connection is given by
\[
 K_{ij,k}(\sigma)=P_k(\sigma)^{-1}F_{\nabla^H}(\partial_i,\partial_j)(\sigma)P_k(\sigma).
\]
For a smooth line subbundle \(\ell_k\) of \(H^{(k)}\) we consider
the second fundamental form
\[
 \mathfrak b_{V,k}\colon\ell_k\longrightarrow H^{(k)}/\ell_k,\qquad
 s\longmapsto\nabla^H_V s\bmod\ell_k .
\]
This expression is tensorial in \(s\). If \(Q\) is the orthogonal
projection onto \(\ell_k\), the norm of \(\mathfrak b_{V,k}\) is
the norm of \((I-Q)(\nabla^{H,\End}_V Q)Q\). Thus the condition
\(\mathfrak b_{V,k}=\rapid\) imposes no condition on the parallel
transport of a complementary subspace.

\begin{proposition}\label{prop:onesided}
Let \(q_k\) be the orthogonal projection onto a line in \(H^{(k)}_0\).
There exist smooth line subbundles \(\ell_k\) over \(D\) with
\((\ell_k)_0=\ran q_k\) and \(\mathfrak b_{\partial_j,k}=\rapid\)
for all \(j\) if and only if
\begin{equation}\label{eq:onesided}
 (I-q_k)K_{ij,k}(\sigma)q_k=\rapid\qquad\text{for all }i,j .
\end{equation}
All estimates are uniform on compact subsets of \(D\). If
\eqref{eq:onesided} holds we may take
\((\ell_k)_\sigma=P_k(\sigma)\ran q_k\). For initial sections as in
Theorem~\ref{thm:hitchin} the resulting sections have an expansion
of the form \eqref{eq:expansion} centered at the same point \(m\).
\end{proposition}

\begin{proof}
For the estimates on a given compact set we work in a slightly
larger closed concentric ball contained in \(D\), so that the
estimates also apply on all the relevant radial segments.
We first observe that \(K_{ij,k}\) and all its derivatives of fixed
order are polynomially bounded in \(k\). In fact, differentiating
the parallel transport along the radii with respect to the endpoint
and applying the argument of Remark~\ref{rem:smooth} to arbitrary
unit initial vectors independent of the endpoint gives polynomial
bounds for the derivatives of \(P_k\) in operator norm. Here the
inhomogeneous term vanishes and it suffices to
start with polynomial bounds. By Lemma~\ref{lem:energy} the inverse
of \(P_k\) is uniformly bounded. For its derivatives we use the
extension \((P_k^*P_k)^{-1}P_k^*\) to the ambient \(L^2\) space.
Finally the commutator of the two Hitchin differential operators is
a differential operator on \(M\) with polynomially bounded
coefficients in local frames. Composing with the Bergman projection
and using the kernel estimates gives the asserted bounds, also for
the derivatives.

Let us suppress \(k\) in the notation and write \(\nabla^H=\dd+A\)
in the above trivialization. Since \(\sum_j\sigma^j A_j(\sigma)=0\),
we get from the curvature formula
\begin{equation}\label{eq:radialgauge}
 \frac{\dd}{\dd t}\bigl(tA_j(t\sigma)\bigr)=t\sum_i \sigma^i K_{ij}(t\sigma),
 \qquad A_j(\sigma)=\int_0^1t\sum_i \sigma^i K_{ij}(t\sigma)\,\dd t .
\end{equation}
In particular \(A\) and its derivatives are polynomially bounded.

We denote by \(p\) the orthogonal projection in the initial fiber
onto the pullback of \(\ell_k\) by \(P_k\). Since both \(P_k\) and
its inverse are uniformly bounded, the same is true of the induced
isomorphisms on the lines and on the quotients. The condition on
the second fundamental form is therefore equivalent to
\[
 (I-p)(\partial_j p+A_j)p=\rapid .
\]
Suppose first that \eqref{eq:onesided} holds. By
\eqref{eq:radialgauge} we have \((I-q)A_jq=\rapid\), so we can take
\(p=q\).

Conversely, suppose that we have such a family of projections \(p\).
Along each radius the connection term vanishes. Using the identity
\[
 \dot p=(I-p)\dot p\,p+((I-p)\dot p\,p)^*
\]
and integrating along the radius we get \(p=q+\rapid\). Put
\(C_j=(I-q)A_j q\). Applying the same identity in the \(j\)-th
direction and using the polynomial bounds on \(A_j\), we obtain
\[
 \partial_jp=-C_j-C_j^*+\rapid .
\]
We average this equality over a segment of length \(k^{-L}\) in the
\(j\)-th direction contained in a slightly larger ball. The average
of \(\partial_jp\) is \(\rapid\) for any fixed \(L\), since
\(p-q=\rapid\). The average of \(C_j+C_j^*\) differs from its value
at the initial point of the segment by at most
 \(2k^{-L}\|\partial_j C_j\|_\infty\). If the derivative is
\(O(k^b)\), then for a prescribed \(d>0\) we choose \(L>b+d\)
and use \(p-q=O(k^{-a})\) with \(a>L+d\). Thus
\(C_j+C_j^*=O(k^{-d})\). Multiplying on the left by \(I-q\) and on
the right by \(q\), and using that \(d\) is arbitrary, we get
\(C_j=\rapid\).

The same estimate holds for the derivatives on smaller balls. Indeed,
we apply successively the Taylor estimate
\[
 \|\partial_i C_j\|_\infty
 \leq 2\eta^{-1}\|C_j\|_\infty+
       \tfrac12\eta\|\partial_i^2 C_j\|_\infty
\]
with \(\eta=k^{-L}\), using the polynomial bounds on the higher
derivatives. Each term in
\((I-q)(\partial_i A_j-\partial_j A_i+[A_i,A_j])q\) now contains
either a derivative of a \(C_i\) or a product of a \(C_i\) with a
polynomially bounded operator. This proves \eqref{eq:onesided}.
The last assertion follows from Remark~\ref{rem:smooth} by taking
the endpoint of the radius as an additional parameter.
\end{proof}

Only the curvature component from the line to the quotient occurs in
\eqref{eq:onesided}. This is a local criterion. On a general base a
global parallel line must also be invariant under the holonomy of
loops. If the curvature is scalar, the line obtained by parallel
transport along the radii is preserved exactly on \(D\).
For the curvature of the uncorrected connection and a sufficient
condition for projective flatness we refer to our joint work with
Gammelgaard \cite[Theorems~4.8 and~1.1]{AG}.

\section{The moduli space of flat \texorpdfstring{\(\mathrm{SU}(2)\)}{SU(2)}-connections}\label{sec:twisted}

Let \(\Sigma\) be a closed oriented surface of genus \(g\geq2\) and
let \(p\) be a point on \(\Sigma\). We shall now apply the above
results to the moduli space \(M\) of flat \(\mathrm{SU}(2)\)-connections
on \(\Sigma\setminus\{p\}\) with holonomy \(-\Id\) around \(p\).
Choosing a standard set of generators for the fundamental group of
\(\Sigma\setminus\{p\}\) we get the description
\begin{equation}\label{eq:oddspace}
 M=\left\{(A_1,B_1,\ldots,A_g,B_g)\in\mathrm{SU}(2)^{2g}:
             \prod_{j=1}^g[A_j,B_j]=-\Id\right\}\big/\mathrm{SU}(2),
\end{equation}
where \(\mathrm{SU}(2)\) acts by simultaneous conjugation. A reducible
representation would take values in a maximal torus and hence the
product of the commutators would be \(\Id\). Thus the stabilizer
of each representation is the center of \(\mathrm{SU}(2)\).
Since the peripheral holonomy is central, the adjoint local system
\(\operatorname{ad} A\) of each such connection \(A\) extends
over \(p\). We have \(H^0(\Sigma,\operatorname{ad} A)=0\) and
hence, by duality, \(H^2(\Sigma,\operatorname{ad} A)=0\).
The deformations with the prescribed peripheral holonomy are
therefore unobstructed, with tangent space
\[
 T_{[A]}M=H^1(\Sigma,\operatorname{ad} A).
\]
The center acts trivially. The Euler characteristic gives the real
dimension \(3(2g-2)\), and compactness follows from
\eqref{eq:oddspace}. Thus \(M\) is a smooth compact manifold,
cf.~\cite[\S2]{A06}.

Let \(\mathcal T\) be the Teichm\"uller space of the closed surface
\(\Sigma\). The Hodge star on harmonic representatives in the above
description of \(T_{[A]}M\) gives the complex structure \(J_\sigma\)
for \(\sigma\in\mathcal T\). Choosing a complex structure on
\(\Sigma\) representing \(\sigma\), we may identify \(M_\sigma\)
by the theorem of Narasimhan and Seshadri \cite{NS} with the moduli
space of stable holomorphic vector bundles of rank two and determinant
isomorphic to \(\mathcal O_{\Sigma_\sigma}(p)\) on \(\Sigma_\sigma\).
We normalize the Goldman symplectic form \(\omega\) such that \([\omega]=c_1(L)\),
where \(L_\sigma\) is the ample generator of the Picard group of
\(M_\sigma\). We take the curvature of \(L\) to be \(-2\pi\ii\omega\).
By \cite[Th\'eor\`eme~F]{DN} the exponent of the canonical bundle
is \(-2\gcd(2,1)=-2\). Hence
\[
 K_{M_\sigma}\simeq L_\sigma^{-2},\qquad
 H^{(k)}_\sigma=H^0(M_\sigma,L_\sigma^k)
\]
in the uncorrected quantization. We stress that \(k\) is the power
of the generator \(L\). With the notation of our joint work with
Masbaum \cite[\S1]{AM}, \(H^{(k)}_\sigma\) is \(Z'_{2k}\).

\subsection{The Hitchin connection on the Verlinde bundle}
The manifold \(M\) is simply connected, cf.~\cite[\S2.1]{Sm}.
In particular \(H^1(M,\R)=0\). The family of K\"ahler structures
is rigid and holomorphic and \(\lambda=2\), cf.~\cite{H,A06},
\cite[Appendix~A]{AGL} and \cite[\S5]{AG}. Since
\(L_\sigma^k\otimes K_{M_\sigma}^{-1}\simeq L_\sigma^{k+2}\)
is ample for all \(k\geq0\), Kodaira vanishing gives constant rank
over all of \(\mathcal T\). The Ricci potential is determined by
\[
 \operatorname{Ric}_\sigma=2\Omega+
     2\ii\partial_\sigma\bar\partial_\sigma F_\sigma,\qquad
 \int_M F_\sigma\,\omega^{3g-3}=0 .
\]
It follows from \eqref{eq:ordinaryH} that the Hitchin connection in
the bundle \(H^{(k)}\) is given by
\begin{equation}\label{eq:Hoperator}
 \nabla^H_V=\partial_V+B_k(V),\qquad
 B_k(V)=\frac{\Delta_{G(V)}+2\nabla_{G(V)\dd_M F}
                         +4k V'[F]}{4(k+1)} .
\end{equation}
The shift by one in this expression is a consequence of our choice
of \(L\).

Fix \(m=[A]\in M\) and let \(\sigma_t\) be a curve in \(\mathcal T\).
Consider the parallel transport of \(e^{(k)}_{m,\sigma_0}\) along this
curve. With \(h=k^{-1/2}\) the denominator in \eqref{eq:reald} is
\(4(1+h^2)\). Thus the shift in the denominator first contributes
to \(\mathcal H_2\). The Ricci potential already occurs through
\(\dot\sigma_t'[F](m)\) in \(\mathcal H_0\), and we have
\[
 \mathcal H_1=C_1+
  \tfrac12\big(G(\dot\sigma_t)\dd_M F\big)^a(m)\mathcal D_a
  +(\dd_M(\dot\sigma_t'[F]))_m\zeta .
\]
The matrix \(B_t\) in
\eqref{eq:riccati} is a \((3g-3)\times(3g-3)\) matrix determined by
the variation of the complex structure at \(m\).

\subsection{The parallel coherent line over Teichm\"uller space}
The Hitchin connection in \(H^{(k)}\) is projectively flat
\cite{H,A06}, cf.~also \cite[Theorem~1.1 and \S5]{AG}.
Since \(\mathcal T\) is contractible, the line
\(\C e^{(k)}_{m,\sigma_0}\) extends uniquely by parallel transport
to a line subbundle over \(\mathcal T\). This determines neither a
phase nor a normalization for a section spanning the line.

\begin{corollary}\label{cor:oddline}
On a coordinate ball in \(\mathcal T\) choose a smooth family of
curves from \(\sigma_0\) to \(\sigma\) depending on \(\sigma\). Let
\(P_k(\sigma)\) denote parallel transport along these curves and put
\[
 u_k(\sigma)=P_k(\sigma)
        \frac{e^{(k)}_{m,\sigma_0}}{\norm{e^{(k)}_{m,\sigma_0}}}.
\]
Then the sections \(v_{N,k}\) of Theorem~\ref{thm:hitchin} satisfy
\begin{equation}\label{eq:oddest}
 \|v_{N,k}-u_k\|+
 \|\nabla^H_V v_{N,k}-\lambda_k(V)v_{N,k}\|=O(h^{N+1}),
 \qquad \nabla^H_V u_k=\lambda_k(V)u_k ,
\end{equation}
uniformly on compact sets for unit tangent vectors \(V\).
\end{corollary}

\begin{proof}
By projective flatness we have
\(\nabla^H_Vu_k=\lambda_k(V)u_k\) for a scalar one-form \(\lambda_k\).
By Remark~\ref{rem:smooth} the difference \(v_{N,k}-u_k\) is
\(O(h^{N+1})\) in the ambient \(C^1\) norm in the parameters, and the
first derivatives of \(u_k\) are bounded. By Lemma~\ref{lem:energy}
the norm of \(u_k\) is bounded from below. Hence \eqref{eq:weak}
implies that \(\lambda_k\) is bounded. Applying the same estimate
to \(v_{N,k}-u_k\) we get \eqref{eq:oddest}.
\end{proof}

\subsection{The level shift and the coherent states}\label{sec:level}
We now consider the quantization with the metaplectic correction.
The Picard group of \(M_\sigma\) is infinite cyclic with generator
\(L_\sigma\), so that the square root of the canonical bundle is
\(\delta_\sigma\simeq L_\sigma^{-1}\). Put \(\ell=k-1\).
The denominator \(4(\ell+1)\) in \eqref{eq:Hoperator} at level \(\ell\)
is then \(4k\). By \cite[Theorem~1.3, (29)--(36)]{AGL} we have
locally over \(\mathcal T\) an isomorphism
\[
  H^0(M_\sigma,L_\sigma^\ell)\ \longrightarrow\
  H^0(M_\sigma,L_\sigma^k\otimes\delta_\sigma)
\]
which identifies the two Hitchin connections up to a scalar one-form.
Under this isomorphism the \(L^2\)-Hermitian structure on the right
induces, up to scale, the \(L^2\)-Hermitian structure with weight
\(e^{F_\sigma}\) on the left. Indeed the curvature of the corrected
line bundle in the \(M\)-directions is
\[
 -\ii k\Omega+\tfrac{\ii}{2}\operatorname{Ric}_\sigma
 =-\ii\ell\Omega-\partial_\sigma\bar\partial_\sigma F_\sigma .
\]
This is the curvature obtained by multiplying the Hermitian metric
on \(L^\ell_\sigma\) by \(e^{F_\sigma}\). On the compact connected
manifold \(M_\sigma\) the two metrics therefore differ only by a
constant factor, which may depend on \(\sigma\).

Let \(T^{(\ell)}_{w,\sigma_0}\) be the Toeplitz operator on
\(H^{(\ell)}_{\sigma_0}\) given by
\(T^{(\ell)}_{w,\sigma_0}s=\Pi^{(\ell)}_{\sigma_0}(ws)\). For two
lines spanned by \(u\) and \(v\) respectively we put
\[
 d([u],[v])^2=1-\frac{|\ang u v|^2}{\|u\|^2\|v\|^2}.
\]

\begin{proposition}\label{prop:shift}
Let \(w=e^{F_{\sigma_0}}\) and put
\[
 s_\ell=\frac{e^{(\ell)}_{m,\sigma_0}}{\norm{e^{(\ell)}_{m,\sigma_0}}},
 \qquad v=\big(T^{(\ell)}_{w,\sigma_0}\big)^{-1}s_\ell .
\]
Then the coherent line associated to \(m\) in the quantization with
the metaplectic correction pulls back to \([v]\). Let \(P_\ell(t)\)
be parallel transport for the uncorrected Hitchin connection at level
\(\ell\) along a curve contained in the above coordinate neighborhood.
With respect to the uncorrected \(L^2\)-Hermitian structure at
\(\sigma_t\) we have
\begin{equation}\label{eq:shift}
 d([P_\ell(t)s_\ell],[P_\ell(t)v])^2
  =\frac{1}{\ell}\norm{\mathcal B_0(0)\big[(\dd_M F_{\sigma_0})_m(\zeta)\,g_0\big]}^2
      +O(\ell^{-2}).
\end{equation}
Put \(F=F_{\sigma_0}\) and
\(\gamma_0=\omega_m(\cdot,J_{\sigma_0}(m)\cdot)\).
The coefficient of \(\ell^{-1}\) equals
\(\lvert\dd_M F(m)\rvert_{\gamma_0}^2/(4\pi)\), so it vanishes
precisely at the critical points of \(F\).
At such a point let \(F_{ij}\) be the
components of the \((2,0)\)-part of its Hessian at \(m\) in the
coordinates \(z_0\) of Theorem~\ref{thm:hitchin}. Then
\begin{equation}\label{eq:shiftcritical}
 d([P_\ell(t)s_\ell],[P_\ell(t)v])^2
  =\frac{1}{2\ell^2}\sum_{i,j}|F_{ij}|^2+O(\ell^{-3}).
\end{equation}
Both estimates are uniform along the curve.
\end{proposition}

\begin{proof}
The above isomorphism is induced by an isomorphism of line bundles
and hence preserves the kernel of evaluation at \(m\). If we write
\(T=T^{(\ell)}_{w,\sigma_0}\), the weighted Hermitian product of
\(s\) and \(v\) is
\[
 \ang{Ts}v=\ang{s}{Tv}=\ang{s}{s_\ell}.
\]
It follows from \eqref{eq:coherent} that \(v\) spans the orthogonal
complement of the kernel of evaluation for the induced metric.

In this proof we put \(h=\ell^{-1/2}\). Write \(c=w(m)\) and
\(A=(T-cI)/c\). For any \(N\geq0\) we have the exact identity
\[
 cv=\sum_{j=0}^N(-A)^j s_\ell+(I+A)^{-1}(-A)^{N+1}s_\ell .
\]
Since \(w>0\) we have \(\norm{(I+A)^{-1}}_{\op}\leq c/\min_M w\).
On holomorphic sections with an expansion at \(m\), application
of \(A\) amounts to multiplication by \((w-c)/c\) followed by
projection. The Taylor expansion at \(m\) and
Lemma~\ref{lem:projector} show that this raises the order in \(h\)
by at least one and preserves the parity rule. In particular the
last term in the identity is \(O(h^{N+1})\) in \(L^2\).
This gives a full expansion of \(cv\), with the same leading term
as \(s_\ell\).

Let \(z=z_0\) and write \(F_i=\partial_{z_i}F(m)\) in our Darboux
coordinates. The coefficient of \(h\) in \(cv-s_\ell\) is
\[
 D_1=-\mathcal B_0(0)\big[(\dd_M F)_m(\zeta)g_0\big]
     =-g_0\sum_i F_i z_i .
\]
It is orthogonal to \(g_0\), and the Bargmann measure gives
\[
 \norm{D_1}^2=\sum_i |F_i|^2
       =\frac{1}{4\pi}\lvert\dd_M F(m)\rvert_{\gamma_0}^2 ,
\]
since \(\gamma_0=\pi^{-1}\sum_i(\dd x_i^2+\dd y_i^2)\) for
\(z_i=x_i+\ii y_i\).

If \(\dd_M F(m)=0\), each application of \(A\) raises the order by
at least two. The quadratic term of \((w-c)/c\) is then the quadratic
term of \(F-F(m)\), and the coefficient of \(h^2\) in \(cv-s_\ell\)
is
\[
 D_2=-\mathcal B_0(0)
     \big[\tfrac12\operatorname{Hess}_m F(\zeta,\zeta)g_0\big]
   =-g_0\left(\tfrac12\sum_{i,j}F_{ij}z_i z_j
                             +\sum_i F_{i\bar i}\right).
\]
Here \(F_{i\bar j}\) denotes the mixed components of the Hessian.
Indeed \(z_i\bar z_j g_0\) projects to \(\delta_{ij}g_0\) and
\(\bar z_i\bar z_j g_0\) projects to zero. Using
\(\ang{z_i z_j g_0}{z_a z_b g_0}
 =\delta_{ia}\delta_{jb}+\delta_{ib}\delta_{ja}\), we get
\[
 \norm{D_2-\ang{D_2}{g_0}g_0}^2=\tfrac12\sum_{i,j}|F_{ij}|^2 .
\]

To see how these coefficients enter the distance along the curve,
put \(U=P_\ell(t)s_\ell\) and \(W=P_\ell(t)cv\). We take \(r=1\)
in general and \(r=2\) at a critical point. The expansions of \(W\)
and \(U\) agree through order \(r-1\). By \eqref{eq:normal} and
\eqref{eq:force} their difference at order \(r\) belongs to the
image of \(\mathcal B_0(t)\) and satisfies the homogeneous leading
equation with initial value \(D_r\). By \eqref{eq:modelmetric} all
inner products of this solution and the common leading term acquire
the same factor
\[
 \exp\left(-2\int_0^t\operatorname{Re}a_s\,\dd s\right)
   =\exp\big(F_{\sigma_0}(m)-F_{\sigma_t}(m)\big).
\]
It cancels in the leading coefficient of the quotient
\[
 d([U],[W])^2
 =\frac{\norm{W-U}^2-|\ang{W-U}U|^2/\norm U^2}{\norm W^2}
 =h^{2r}\norm{D_r-\ang{D_r}{g_0}g_0}^2+O(h^{2r+2}).
\]
The odd powers of \(h\) vanish in the inner products by parity,
and the denominators are bounded away from zero by
Lemma~\ref{lem:energy} and the initial expansions. This proves
\eqref{eq:shift} and \eqref{eq:shiftcritical}.
\end{proof}

\subsection{The action of a Dehn twist}
We use a diffeomorphism of \(\Sigma\) fixing a disk about \(p\)
pointwise. It acts on \(M\) by its pointed mapping class and on
\(\mathcal T\) by the underlying mapping class of the closed
surface. The action on \(M\) need not factor through the latter
group, cf.~\cite[\S\S1.2--1.4]{C16} and \cite[\S2.1]{Sm}.
For a given such symplectomorphism \(\tau\) of \(M\) we choose
a unitary connection-preserving lift to \(L\). Indeed
\(\tau^*L\otimes L^*\) is flat and \(M\) is simply connected,
so a unit parallel section gives such a lift, unique up to phase.
In the corrected case we also choose a lift of the induced
isomorphism of the canonical bundles to the half-form bundles.
The two local choices of square root give a double cover of \(M\),
which is trivial by simple connectivity. The resulting sign
ambiguity, like the phase of the prequantum lift, disappears on
lines.

The quantum action is obtained by composing the lift from the
fiber over \(\sigma\) to that over \(\tau\sigma\) with parallel
transport back to \(\sigma\), cf.~\cite{A06} and \cite[\S2.1]{C16}.
We shall compare the lift and parallel transport into the fiber
over \(\tau\sigma\) at a fixed point of \(\tau\) on \(M\).

\begin{example}\label{ex:oddreturn}
Identifying \(\mathrm{SU}(2)\) with the unit quaternions we consider
the point \(m\) of \eqref{eq:oddspace} given by
\[
  (A_1,B_1)=(\mathbf i,\mathbf j),\qquad (A_j,B_j)=(1,1)
  \quad(2\leq j\leq g).
\]
The first commutator is \(-\Id\). This is one of the representations
with finite image considered in \cite[\S7]{A07}. Let \(\tau\) be
the Dehn twist about \(a_2\), supported away from the disk about
\(p\). With the standard choice of based generators its action
replaces \(B_2\) by \(B_2 A_2^{\pm1}\) and leaves the other entries
unchanged. In particular \(\tau\) fixes \(m\).

The circle action associated to \(a_2\) in the description of Charles
and March\'e \cite[\S3]{CM} is defined on the open set where the
holonomy along \(a_2\) is noncentral. Since \(A_2=\Id\) at \(m\),
we compute the differential of \(\tau\) directly in the holonomy
coordinates. The differential of the commutator at \((1,1)\) vanishes,
as do the components of infinitesimal conjugation in all pairs
with index \(j\geq2\). Thus the variations of these pairs give
a subspace of \(T_mM\) of dimension \(6(g-1)\) and hence exhaust
\(T_mM\). On the second pair the differential \(D=\dd\tau_m\) acts by
\[
  (X,Y)\longmapsto (X,Y\pm X),\qquad X,Y\in\mathfrak{su}(2),
\]
and on the remaining pairs with \(j\geq3\) it acts by the identity.
Thus \((D-I)^2=0\) and \(D-I\) has rank three.
In particular the powers of \(D\) are unbounded. If \(D\) preserved
a compatible complex structure \(J\), it would preserve the positive
definite metric \(\omega_m(\cdot,J\cdot)\). We conclude, using the
push-forward convention, that
\[
 J_{\tau\sigma}(m)=DJ_\sigma(m)D^{-1}\ne J_\sigma(m).
\]
By naturality of the Bergman projection the lift of \(\tau\) takes
\(\C e^{(k)}_{m,\sigma}\) to \(\C e^{(k)}_{m,\tau\sigma}\). By
Corollary~\ref{cor:angle} the limiting angle between this line and
the parallel translate of \(\C e^{(k)}_{m,\sigma}\) is strictly
positive.
\end{example}

At this point \(m\) we can also apply the second part of
Proposition~\ref{prop:shift}. Indeed the two involutions which
change the sign of \(A_1\) and \(B_1\), respectively, correspond to
tensoring by flat line bundles of order two. They preserve the
adjoint local system, the Hodge star description of \(J_\sigma\)
and the Goldman form. Hence they preserve the normalized Ricci
potential \(F_\sigma\). Both fix \(m\), since the respective sign
changes are undone by conjugation by \(\mathbf j\) and \(\mathbf i\).
On each \(\mathfrak{su}(2)\) summand of the above tangent space
their differentials are the half-turns about these two axes.
These have no common nonzero invariant covector. It follows that
\(\dd_M F_\sigma(m)=0\) for every \(\sigma\), so that the squared
distance in \eqref{eq:shift} is \(O(\ell^{-2})\) at \(m\), with
coefficient given by \eqref{eq:shiftcritical}.

We return to the comparison with the lift of the Dehn twist.
The conclusion of Example~\ref{ex:oddreturn} holds for every fixed
initial quadratic form as in Theorem~\ref{thm:hitchin}. We make no
assertion of uniformity as \(\norm S_{\op}\) tends to one.

\begin{corollary}\label{cor:fixed}
Let \(m\) and \(\tau\) be as in Example~\ref{ex:oddreturn}. Let
a sequence of holomorphic initial sections at \(\sigma\) satisfy
the global \(L^2\) expansion \eqref{eq:expansion} at \(t=0\) as in
Theorem~\ref{thm:hitchin}, centered at \(m\) with fixed leading
Gaussian \eqref{eq:squeezed}. Then the angle in \(L^2\) between
its parallel translate to \(\tau\sigma\) and its image under the
lift of \(\tau\) has a limit strictly between \(0\) and \(\pi/2\).
\end{corollary}

\begin{proof}
To the initial Gaussian we associate the complex Lagrangian subspace
\(\Lambda=\{\bar z=S z\}\) of \(T_mM\otimes\C\) as in
\eqref{eq:graph}. Since \(I-S^*S>0\), the subspaces \(\Lambda\) and
\(\bar\Lambda\) are complementary. Furthermore, for
\(0\ne v\in\Lambda\) we have
\[
 -\ii\Omega_m(v,\bar v)=|z|^2-|Sz|^2>0 .
\]
Thus \(\Lambda\) is the \((1,0)\)-space of a compatible complex
structure \(K\). We have seen in Section~\ref{sec:heat} that the
subspace associated to the parallel translate is again \(\Lambda\).
We claim that the subspace associated to the image under the lift
of \(\tau\) is \(D\Lambda\), where \(D=\dd\tau_m\).

Write the initial section as \(R_h f+O(h)\) in \(L^2\), where
\(f\) is its leading Gaussian. Since the lift is unitary the
remainder contributes \(O(h)\) in the final fiber. In the fixed
Darboux chart the image of a radius differs from the radius to
the same endpoint by \(O(|Z|^2)\). The strip between the two curves
has length \(O(|Z|)\) and width \(O(|Z|^2)\), so its symplectic area
is \(O(|Z|^3)\). The prequantum lift preserves the connection.
After removing a constant phase the change of radial frames in
\(L^k\) is thus a phase with argument \(O(k|Z|^3)\).
In the rescaled coordinates the lifted model, near the origin and
apart from this constant phase, takes the form
\[
 e^{\ii O(h|\zeta|^3)}
 f\big(D^{-1}\zeta+O(h|\zeta|^2)\big)
 \big(1+O(h|\zeta|)\big),
\]
where the last factor accounts for the smooth half-form lift when
present. Shrinking the chart, every point on the segment between
the two arguments of \(f\) has norm at least \(c|\zeta|\) for some
\(c>0\). The mean value estimate and \(|e^{\ii x}-1|\leq |x|\)
therefore bound the difference from \(f(D^{-1}\zeta)\) by \(h\)
times a polynomial in \(|\zeta|\) times a decaying Gaussian.
Cutoff errors are rapidly decreasing in \(k\). This gives an
\(O(h)\) error in \(L^2\) and proves the claim, since \(D\)
intertwines the initial and final polarizations.

If \(D\Lambda=\Lambda\), then \(D\) preserves \(K\) and hence the
positive definite metric \(\omega_m(\cdot,K\cdot)\), contradicting
the unboundedness of its powers. In a common final coframe let
\(S_1,S_2\) be the graph matrices of \(\Lambda,D\Lambda\),
respectively. The squared cosine of the limiting angle is given
by \eqref{eq:twographs} with these matrices. It is positive since
\(\norm{S_2^*S_1}_{\op}<1\), and strictly less than one by strict
Cauchy--Schwarz, since the distinct graphs give linearly
independent Gaussians.
\end{proof}

\appendix
\section{Preservation of holomorphic sections}\label{sec:preserve}
We give the local calculation for the conventions of
Section~\ref{sec:hintro}. Fix \(V\), put \(G=G(V)\) and take normal
holomorphic coordinates for the metric associated to \(\Omega\).
Write
\[
 \Omega_{i\bar b}=\ii g_{i\bar b},\qquad
 \operatorname{Ric}_{i\bar b}=\ii R_{i\bar b},\qquad
 A_{\bar b}^{\,j}=g_{i\bar b}G^{ij},\qquad
 D_{\bar b}=g_{i\bar b}\nabla_jG^{ij}.
\]
Multiplying the K\"ahler metric by the constant \(2\pi\) changes
neither its Levi-Civita connection nor its Ricci form.
Let \(s\) be a smooth family of holomorphic sections. For a fixed
spatial vector field \(X\) we have
\([V,X^{0,1}]=\tfrac{\ii}{2}V[J]X\).
Differentiating \(\nabla_{X^{0,1}}s=0\) in the parameter direction,
and taking \(X=\partial_{\bar b}\) at the point in question, gives
\[
 \nabla_{\bar b}\nabla^r_Vs
   =\tfrac12 A_{\bar b}^{\,j}\nabla_j s-R^r(V,\partial_{\bar b})s .
\]
Here \(R^r\) denotes the curvature of the reference connection.

\smallskip
\noindent\emph{Without half-forms.}
The mixed curvature is zero. Commuting the barred derivative through
the divergence in \(\Delta_G\), using \(\nabla_{\bar b}G=0\), gives
\[
 \nabla_{\bar b}\Delta_Gs
  =-(2kg_{i\bar b}+R_{i\bar b})G^{ij}\nabla_js-kD_{\bar b}s .
\]
The two line curvature terms come from the two differentiations of
the section. The Ricci term is the contraction of the curvature on
the vector index of \(G\nabla s\). Put \(F_i=\partial_i F\),
\(F_{i\bar b}=\partial_i\partial_{\bar b}F\) and \(f=V'[F]\).
By the Ricci potential equation and \cite[Proposition~2.7]{AG},
\[
 R_{i\bar b}=\lambda g_{i\bar b}+2F_{i\bar b},\qquad
 4\partial_{\bar b}f=D_{\bar b}+2A_{\bar b}^{\,j}F_j .
\]
Since
\[
 \nabla_{\bar b}\nabla_{Y_V}s
     =G^{ij}F_{i\bar b}\nabla_j s-kA_{\bar b}^{\,j}F_j s ,
\]
the scalar terms and the Hessian terms cancel. Thus
\[
 \nabla_{\bar b}(\Delta_G+2\nabla_{Y_V}+4kf)s
       =-(2k+\lambda)A_{\bar b}^{\,j}\nabla_j s .
\]
After division by \(4k+2\lambda\) this cancels
\(\nabla_{\bar b}\partial_Vs\), proving the assertion for
\eqref{eq:ordinaryH}.

\smallskip
\noindent\emph{With half-forms.}
The spatial curvature of \(\delta\) is
\(\tfrac{\ii}{2}\operatorname{Ric}\). The mixed curvature and the
corresponding divergence calculation are given by
\cite[Proposition~4.3 and Lemma~5.4]{AGL}. In our notation they read
\[
 \begin{aligned}
 R^r(V,\partial_{\bar b})&=-\tfrac14 D_{\bar b},\\
 \nabla_{\bar b}\Delta_G^\delta s
    &=-2k A_{\bar b}^{\,j}\nabla_js-kD_{\bar b}s
      +\tfrac12\nabla_j(G^{ij}R_{i\bar b})s .
 \end{aligned}
\]
The last term cancels \((\partial_{\bar b}\beta(V))s\) by the
definition of \(\beta\). Dividing the remaining terms by \(4k\)
gives \(-\nabla_{\bar b}\nabla^r_Vs\), as required for
\eqref{eq:halfH}.

\end{document}